\documentclass[11pt,a4paper,twoside]{article}
\usepackage[T1]{fontenc}
\usepackage{amsmath,amsthm,amssymb,mathpazo}
\usepackage{microtype}
\usepackage[textwidth=146mm,textheight=226mm,heightrounded,
            headheight=15pt,headsep=7mm,footskip=12mm,centering]{geometry}
\usepackage{titlesec,fancyhdr,enumitem}
\usepackage[unicode,hidelinks,pdfencoding=auto]{hyperref}
\hypersetup{pdftitle={The strong Atiyah conjecture for graphs of groups with arbitrary edge groups},
 pdfauthor={Nidhal Mghirbi and Seth Douglas},
 pdfkeywords={strong Atiyah conjecture, universal localization, graph of groups, von Neumann dimension}}
\titleformat{\section}{\large\bfseries}{\thesection}{.7em}{}
\titleformat{\subsection}{\normalsize\bfseries}{\thesubsection}{.6em}{}
\titlespacing*{\section}{0pt}{3ex plus .6ex minus .4ex}{1.4ex plus .2ex}
\titlespacing*{\subsection}{0pt}{2.3ex plus .5ex minus .3ex}{.9ex plus .1ex}
\setlist[enumerate]{label=\textup{(\roman*)},leftmargin=2.2em,topsep=.5em,
 itemsep=.2em,parsep=0pt}
\allowdisplaybreaks[1]
\numberwithin{equation}{section}
\newtheorem{mainthm}{Theorem}

\newtheorem{maincor}[mainthm]{Corollary}
\newtheorem{theorem}{Theorem}[section]
\newtheorem{lemma}[theorem]{Lemma}
\newtheorem{proposition}[theorem]{Proposition}
\newtheorem{corollary}[theorem]{Corollary}
\theoremstyle{definition}
\newtheorem{definition}[theorem]{Definition}
\newtheorem{example}[theorem]{Example}
\theoremstyle{remark}
\newtheorem{remark}[theorem]{Remark}
\newcommand{\C}{\mathbb C}
\newcommand{\Q}{\mathbb Q}
\newcommand{\Z}{\mathbb Z}
\newcommand{\R}{\mathbb R}
\newcommand{\N}{\mathcal N}
\newcommand{\U}{\mathcal U}
\newcommand{\B}{\mathcal B}
\newcommand{\T}{\mathcal T}
\newcommand{\LC}{\mathcal C}
\newcommand{\V}{\mathcal V}
\newcommand{\W}{\mathcal W}
\newcommand{\Tr}{\operatorname{Tr}}
\newcommand{\rk}{\operatorname{rk}}
\newcommand{\im}{\operatorname{im}}
\newcommand{\Aut}{\operatorname{Aut}}
\newcommand{\SL}{\operatorname{SL}}
\newcommand{\GL}{\operatorname{GL}}

\newcommand{\Hom}{\operatorname{Hom}}
\newcommand{\Tor}{\operatorname{Tor}}
\newcommand{\Ext}{\operatorname{Ext}}
\newcommand{\lcm}{\operatorname{lcm}}
\newcommand{\diag}{\operatorname{diag}}
\newcommand{\supp}{\operatorname{supp}}

\newcommand{\test}{\mathsf H}

\newcommand{\loc}[1]{K[#1]_{\Sigma_{#1}}}

\begin{document}
\thispagestyle{plain}
\begin{flushleft}
{\LARGE\bfseries The strong Atiyah conjecture for graphs of groups\\[.14em]
with arbitrary edge groups\par}
\vspace{1.1em}
{\large Nidhal Mghirbi \quad Seth Douglas\par}
\vspace{.4em}
{\small 30 December 2026\par}
\end{flushleft}
\vspace{.5em}
\noindent\textbf{Abstract.}
We prove the strong, algebraic and center-valued Atiyah conjectures for groups of bounded torsion obtained from finite groups by directed unions and graphs of groups with arbitrary edge groups. We also identify the regular closure of the group algebra with its universal localization at the matrices invertible over the affiliated operators. This proves Conjecture~7.2 of S\'anchez-Peralta. The same conclusions hold with Linnell's class as the starting class. The proof expresses a von Neumann rank as a minimum over edge projections. We find a minimizing projection over the regular closure of the edge algebra by adjoining free letters centralizing a subgroup and differentiating linear relations in a universal localization. Applications include exact ranks over subgroups of \(\GL_2(\Q)\) and invariance of ranks under automorphisms of the complex field.

\smallskip
\noindent{\small\textbf{Mathematics Subject Classification (2020).}
20E06, 16S34, 20E08, 46L10.\par}

\section{Introduction}\label{sec:intro}

Let \(G\) be a discrete group and let \(K\) be a subfield of \(\C\) closed under complex conjugation. A matrix over \(K[G]\) acts by left convolution on columns of square-summable functions on \(G\). Its \emph{rank} is the von Neumann dimension of the closure of its image. We normalize the rank of an identity matrix of size \(n\) to be \(n\). Write
\[
 \Lambda_K(G)=\big\langle\rk_G M : M\text{ a finite matrix over }K[G]\big\rangle_{\Z},
 \qquad d(G)=\lcm_{F\le G,\ |F|<\infty}|F|.
\]
We say that \(G\) has \emph{bounded torsion} if \(d(G)<\infty\). Averaging over \(F\) gives a projection of rank \(1/|F|\). The strong Atiyah conjecture asserts that these numbers generate the entire rank group when torsion is bounded.

Let \(\T\) be the smallest class containing the finite groups and closed under directed unions and fundamental groups of graphs of groups. In the latter operation only the vertex groups are required to belong to the class. Throughout, graphs of groups are connected and the incidence maps are injective.

\begin{mainthm}\label{A}
Let \(G\in\T\) have bounded torsion. Then
\[
                   \Lambda_K(G)=d(G)^{-1}\Z .
\]
The algebraic and center-valued Atiyah conjectures hold for \(G\) over \(K\). The canonical map from the universal localization of \(K[G]\) at the matrices invertible over the affiliated operators to the \(*\)-regular closure of \(K[G]\) in that ring is an isomorphism.
\end{mainthm}

This is Conjecture~7.2 of S\'anchez-Peralta \cite{SP}. No finite generation condition is imposed on the edge groups. In particular the theorem applies to any amalgam of two free groups over a common subgroup, even a subgroup of infinite rank. It also applies to an arbitrary iteration of such splittings and directed unions, in the precise sense of the definition of \(\T\).

\subsection{The algebraic conclusions}
Write \(U_G=\U(\N(G))\) for the ring of operators affiliated to the group von Neumann algebra and \(R_G\) for the \(*\)-regular closure of \(K[G]\) in \(U_G\). Let \(\Sigma_G\) consist of the square matrices over \(K[G]\) invertible in \(U_G\). The two ring-theoretic assertions of Theorem~\ref{A} are
\begin{equation}\label{eq:outputs}
 \bigoplus_{F\le G,\ |F|<\infty}K_0(K[F])\longrightarrow K_0(R_G)
       \quad\text{is onto},\qquad
 \loc{G}\xrightarrow{\;\sim\;}R_G .
\end{equation}
The first map extends scalars. The second assertion says that every unital ring map out of \(K[G]\) inverting \(\Sigma_G\) factors uniquely through \(R_G\). The center-valued assertion says that the center-valued dimensions of kernels of \(K[G]\)-matrices belong to the additive group generated by the center-valued traces of projections in the \(K[F]\). It will follow directly from the first map in \eqref{eq:outputs}. We explain the equivalent formulation for finitely presented modules in the proof.

We shall use two further classes. Linnell's class \(\LC\) is generated by free groups under directed unions and extensions with elementary amenable quotient. Write \(\W\) for its closure under directed unions and fundamental groups of graphs of groups. Let \(\V\) be the smallest class containing the trivial group and closed under subgroups, directed unions, passage to finite-index overgroups and fundamental groups of graphs of groups. We will see that
\[
                         \T\subseteq\W\subseteq\V .
\]

\begin{mainthm}\label{B}
Theorem~\ref{A} holds with \(\W\) in place of \(\T\). If \(G\in\V\) and \(\Lambda_K(G)\) is discrete, then \(\loc{G}\simeq R_G\) canonically and
\[
                         R_G\cap U_H=R_H\qquad(H\le G).
\]
For \(G\in\V\) with \(\Lambda_{\C}(G)\) discrete, every automorphism of \(\C\) preserves the ranks of matrices over \(\C[G]\).
\end{mainthm}

The last two assertions use discreteness, without prescribing the positive generator of the rank group. This distinction is important at finite extensions. Passing to a torsion-free subgroup of finite index can give a denominator larger than the least common multiple of the finite subgroup orders.

\begin{mainthm}\label{C}
Every subgroup of \(\GL_2(\Q)\) belongs to \(\T\) and satisfies all the conclusions of Theorem~\ref{A}. The denominators of \(\SL_2(\Q)\) and \(\GL_2(\Q)\) are \(12\) and \(24\), respectively. There are selfadjoint elements of \(\Z[\SL_2(\Z)]\) and \(\Z[\GL_2(\Z)]\) with kernel dimensions \(1/12\) and \(1/24\), respectively.
\end{mainthm}

For example, \(\SL_2(\Z[1/2])\) has denominator \(12\), although the index of every torsion-free subgroup of finite index is divisible by \(24\). The sign of a permutation detects the extra factor two (Proposition~\ref{prop:transfer}).

\begin{maincor}\label{D}
Let \(G\in\W\) be torsion-free. Then \(R_G\) is a division ring containing \(K[G]\). In particular, for every field \(k\) of characteristic zero the group algebra \(k[G]\) has no zero divisors.
\end{maincor}
\begin{proof}
Here \(d(G)=1\), so every matrix over \(R_G\) has integral rank by Theorem~\ref{B} and Lemma~\ref{lem:grid}. A nonzero element \(x\) has positive rank, hence rank one, and its Moore--Penrose inverse satisfies \(xx^\dagger=x^\dagger x=1\). For the second assertion, the coefficients of two elements of \(k[G]\) with product zero generate a field that embeds in \(\C\). Apply the first assertion with \(K=\C\).
\end{proof}

For a single graph of groups whose vertex groups are torsion-free and satisfy the strong Atiyah conjecture, Fisher and S\'anchez-Peralta \cite[Corollary~3.12]{FSP} embedded the group algebra in an abstract division ring. Theorem~\ref{B} allows one to iterate the construction, and it finds the division ring inside \(U_G\).

\subsection{A single edge}
Here is the problem that arises already for \(G=A*_C B\). By adding identity blocks and making elementary operations, a matrix over \(K[G]\) can be written as a product \(XY\), with \(X\) over \(K[A]\) and \(Y\) over \(K[B]\). If the intermediate dimension is \(n\), we prove under a compatibility condition that
\begin{equation}\label{eq:oneedge}
 \rk_G(XY)=
  \min_{e=e^*=e^2\in M_n(R_C)}
   \left\{\rk_A(Xe)+\rk_B((1-e)Y)\right\}.
\end{equation}
Each proposed cost bounds the rank from above, by splitting at \(e\). For the opposite inequality there are two separate issues. One must find a projection giving equality. One must then show that it can be chosen over \(R_C\). An arbitrary projection over \(\N(C)\) can have a trace outside the rank group.

Let \(P=\ker X\) and \(Q=\im Y\) in affiliated modules. If \(W\) is the image of \(e\), minimizing the cost amounts to maximizing
\[
                  |P\cap W|+|Q\cap W|-|W|.
\]
Here and below vertical bars denote dimension after extension to the ambient affiliated ring. The maximum over analytic edge modules is \(|P\cap Q|\). We deduce this from the atom theorem of Belinschi, Bercovici and Liu \cite{BBL}. To pass to \(R_C\), we associate to \(W\) the decreasing family of largest rational maximizers of
\[
                 L\longmapsto |L\cap W|-t|L|,\qquad 0<t\le1.
\]
Compatibility means that taking these maximizers commutes with induction from \(C\) to either endpoint. An averaging inequality then gives equality in \eqref{eq:oneedge} for every member of the family. In a graph the same parameter works at all ends of all edges.

There is a second use of this argument. Equality in \eqref{eq:oneedge} gives a factorization through a projective module of exactly the right dimension. The factorization exists \emph{before} passing to the affiliated ring. This is the point that lets one prove injectivity of the universal localization map and keep track of projective classes.

\subsection{Why arbitrary subgroups occur}
To prove compatibility of \(C\le A\), we adjoin letters \(x_{ij}\) which commute with \(C\) and are otherwise free. Let \(P\) be a rational submodule of \(R_A^n\). On \(q\) copies of \(P\) consider the rectangular matrix \((x_{ij})_{p\times q}\), acting by scalar blocks. Each rational \(C\)-module \(W\le R_C^n\) gives the lower bound
\[
                    q|P\cap W|-p|W|
\]
for its nullity. Under a localization hypothesis we recover the entire kernel dimension from one such \(W\). The proof differentiates the linear relations satisfied by the kernel and extracts columns over \(R_C\). Varying \(p/q\) and applying the averaging argument in the opposite direction proves compatibility.

This raises a question of logical order. We want localization for a graph, but to check its edge hypotheses we have just used localization for another graph. The group with the extra letters is a semidirect product of a free group by \(A\), with \(A\) permuting the free basis. We prove the induction statement for \emph{all finite towers} of such products above each group at once. When we reach a graph, the extra level is needed only over a vertex group, where every height is already available. Over the trivial group the first nontrivial level gives an action on a free Cayley tree and reduces the height. This yields a direct proof for \(\T\).

\subsection{Earlier work and organization}
Atiyah's question about \(L^2\)-Betti numbers \cite{Atiyah} led to the rank formulation above. Without the torsion bound even the group generated by reciprocal finite subgroup orders need not contain all ranks \cite{GLSZ}. Linnell \cite{Linnell} proved the strong conjecture for groups of bounded torsion in \(\LC\). It is also known for virtually cocompact special groups, by Schreve \cite{Schreve} and Jaikin-Zapirain \cite{Jaikin}, and for locally indicable groups, by Jaikin-Zapirain and L\'opez-\'Alvarez \cite{JZLA}. Farkas and Linnell \cite[Theorems~1.1 and~7.4]{FarkasLinnell} treated, over the algebraic numbers, torsion-free finite extensions of congruence subgroups over the \(p\)-adic integers and torsion-free pro-\(p\) groups of finite rank. For a matrix group with torsion, a torsion-free subgroup of finite index only gives a common denominator. The exact value is the point of Theorem~\ref{C}. The center-valued theorem of Knebusch, Linnell and Schick \cite{KLS} gives the starting case for the extension to \(\W\).

A proposed permanence theorem of Dicks and Schick \cite{DicksSchick} was withdrawn. S\'anchez-Peralta \cite[Theorems~1.1, 1.2 and~1.6]{SP} proved permanence for finite edges and obtained the localization and Atiyah conclusions for the countable groups of bounded torsion in the class where each graph step is virtually locally indicable. Our argument uses neither restriction. For instance it applies to finitely presented infinite simple lattices in products of trees. In Section~\ref{sec:applications} we also give an example combining such a lattice with an infinitely generated edge.

There are related combination theorems for division-ring embeddings \cite{FSP,FGS}. Here one has to identify ranks in the regular representation, including in the presence of finite subgroups. Jaikin-Zapirain \cite{Jaikin} proves independence of coefficients and algebraic eigenvalue results for sofic groups. We obtain such results from the graph version of \eqref{eq:oneedge} for the groups in Theorem~\ref{B} with discrete complex rank group. The recent work of Bunina, Miasnikov and Muliarchyk \cite{BMM} treats torsion-free subgroups of hyperbolic groups. Our graph hypotheses allow, for example, \(\Z^2\), and do not require hyperbolicity.

Sections~\ref{sec:prelim}--\ref{sec:graph} establish the rank formula. Section~\ref{sec:loc} turns an attaining factorization into the two maps in \eqref{eq:outputs} relative to the vertex rings. Sections~\ref{sec:der} and~\ref{sec:tower} prove compatibility and the main theorems on groups. The final sections treat coefficient fields, effective ranks and applications.

\section{Dimensions and free intersections}\label{sec:prelim}

\subsection{Two rings attached to a group}
For a finite von Neumann algebra \(M\) with faithful normal tracial state \(\tau\), write \(U(M)\) for its ring of affiliated operators. We use right modules and let matrices act on the left. On matrices \(\Tr\) is the sum of the diagonal traces. Our convention for a group is the left regular representation with \(\tau_G(x)=\langle x\delta_1,\delta_1\rangle\). For the facts about affiliated rings used here see \cite{Berberian,Reich,Luck}.

For a rectangular affiliated matrix \(T\) of size \(a\times b\), polar decomposition and inversion of the absolute value on its support give the Moore--Penrose inverse \(T^\dagger\). In particular
\[
 \im T=TT^\dagger U(M)^a,\qquad
 \ker T=(1-T^\dagger T)U(M)^b.
\]
The two generating matrices are orthogonal projections. The dimension of \(pU(M)^a\) is \(\Tr(p)\), and the rank of \(T\) is the dimension of its image. In the bounded case these numbers agree with Hilbert space dimensions in the von Neumann sense, taking the closure of the image. All eigenspaces used below refer to kernels.

Finitely generated submodules of finite free modules over a regular ring are direct summands. Finite sums and intersections of such modules are again of this kind. Over \(U(M)\) the sum and intersection correspond to the join and meet of projections. For the sum, take the image of the row \((p\ q)\). Dimension is additive on split sequences and faithful on finite projectives, so in particular
\begin{equation}\label{eq:mod}
 |P+Q|+|P\cap Q|=|P|+|Q|,\qquad
 P\subseteq Q,\ |P|=|Q|\ \Longrightarrow\ P=Q .
\end{equation}

An inclusion of groups \(H\le G\) induces inclusions of the von Neumann and affiliated rings preserving supports and traces. Indeed the restriction of the regular representation is a sum of copies of the regular representation of \(H\). Extension of scalars preserves the sums, intersections, images and kernels just described. This follows by tensoring their split exact sequences. We use the same letter for a module and its extension when the ambient ring is specified by the formula.

The ring \(R_G\) is obtained by closing \(K[G]\) under ring operations, adjoints and entries of Moore--Penrose inverses in every matrix size. To see that this agrees with the usual \(*\)-regular closure, let \(I\subseteq U_G\) be a regular subring closed under adjoints. For a matrix \(M\) over \(I\) choose an inner inverse \(b\) of \(M^*M\) over \(I\), so \(M^*MbM^*M=M^*M\). This is possible by matrix regularity. Then \(MbM^*\) is the orthogonal image projection of \(M\). It fixes \(\im M\) because \(\ker M^*M=\ker M\), and vanishes on \(\ker M^*\). Doing the same for \(M^*\) and sandwiching an inner inverse of \(M\) between the two support projections gives \(M^\dagger\) in \(I\). Conversely closure under these operations gives a regular ring with proper involution. In particular \(R_H\subseteq R_G\), and \(R_G\) commutes with directed unions.

\begin{lemma}\label{lem:grid}
Every matrix over \(R_G\) has rank in \(\Lambda_K(G)\). If this group is discrete, then \(R_G\) is semisimple Artinian. Both conclusions apply to every subgroup with the same rank bound.
\end{lemma}
\begin{proof}
We give the argument since we will also need its projective version. The graph of a matrix over \(K[G]\) is cut out by finitely many homogeneous linear equations over this ring. Allow auxiliary columns that are then projected away. Such descriptions are closed under addition and composition of maps, assembly into matrices and restriction to a coordinate. For the map \(y\mapsto M^\dagger y\), use
\[
                  z=M^*w,\qquad M^*(Mz-y)=0 .
\]
The unique \(z\) satisfying these conditions for some \(w\) is \(M^\dagger y\), since \(M\) maps \(\im M^*\) isomorphically onto \(\im M\). Keeping the descriptions for each map and its adjoint simultaneously proves the assertion about graphs by induction on expressions, using \((M^\dagger)^*=(M^*)^\dagger\).

Consequently the image of an \(R_G\)-matrix is of the form \(\pi(\ker A)\) with \(A\) over \(K[G]\) and \(\pi\) a coordinate projection. This holds over \(R_G\) itself, since the preceding operations are available there. The kernel of the restricted projection is \(\ker\binom{A}{\pi}\). Splitting the sequences gives
\begin{equation}\label{eq:classes}
 [\pi(\ker A)]=\left[\im\binom{A}{\pi}\right]-[\im A]\qquad\text{in }K_0(R_G).
\end{equation}
Apply dimension to obtain the rank assertion. Compare \cite[Corollary~6.2]{Jaikin}.

If \(\Lambda_K(G)=D^{-1}\Z\), every nonzero projection over \(R_G\) has trace at least \(1/D\). If \(pR_G\) is not simple, take a nonzero element \(x\) of a proper nonzero submodule. Then \(xx^\dagger R_G=xR_G\) splits off, and \(xx^\dagger\le p\). Repeated splitting of the identity terminates after at most \(D\) simple summands. This proves semisimplicity. Finally \(\Lambda_K(H)\subseteq\Lambda_K(G)\) by rank preservation.
\end{proof}

\subsection{An analytic minimum}
Suppose \(M_0,M_1\subseteq M\) are unital von Neumann subalgebras with common unital von Neumann subalgebra \(\B\). Write \(E:M\to\B\) for the trace-preserving conditional expectation. Recall that freeness over \(\B\) means that the expectation of every alternating product of centered elements of the two algebras is zero. This passes to matrix amplifications, by expanding entries, and to corners cut down by a projection in the common algebra.

\begin{theorem}[Free intersection formula]\label{thm:analytic}
Suppose \(M_0,M_1\) are free over \(\B\). Let \(p\in M_m(M_0)\), \(q\in M_m(M_1)\) be projections. Put \(h=p\wedge q\) and \(e=\supp E_m(h)\), with expectation taken entrywise. Then
\begin{equation}\label{eq:free}
 \Tr h=\max_w\{\Tr(p\wedge w)+\Tr(q\wedge w)-\Tr w\},
\end{equation}
where \(w\) runs over projections in \(M_m(\B)\). The least maximizer is \(e\).
\end{theorem}
\begin{proof}
Faithfulness applied to \((1-e)h(1-e)\) shows \(h\le e\), and any projection in the common algebra containing \(h\) contains \(e\). By \eqref{eq:mod} the expression in braces is bounded above by \(\Tr(h\wedge w)\). Thus equality forces \(w\ge e\), and we need only prove equality at \(e\). We may assume \(h\ne0\).

Work in the \(e\)-corner with normalized trace \(\tau_e\) and put \(p'=p\wedge e,\ q'=q\wedge e\). Their meet is \(h\). First assume that \(E_m(h)\) is invertible in this corner. The kernel projection of \(2e-p'-q'\) is \(h\), by positivity of the two summands \(e-p'\) and \(e-q'\). Apply the atom theorem of Belinschi, Bercovici and Liu \cite[Theorem~3.5(vii)]{BBL} to the sum \(p'+q'\) at \(2e\). It gives selfadjoints \(b_0,b_1\) in the common corner such that the kernel projections of \(b_0-p'\) and \(b_1-q'\) have meet \(h\) and traces adding to \(1+\tau_e(h)\). In particular \(b_i h=h\). Taking expectation gives \(b_i E_m(h)=E_m(h)\), hence \(b_i=e\). Restoring the original trace yields
\begin{equation}\label{eq:meet}
                    \Tr h=\Tr p'+\Tr q'-\Tr e .
\end{equation}

Full support of \(E_m(h)\) in the corner need not give a bounded inverse. Let \(d_j=1_{[0,1/j)}(E_m(h))\) there, so \(\Tr d_j\to0\). Enlarge \(p'\) and \(q'\) to \(p_j=p'\vee d_j\) and \(q_j=q'\vee d_j\) in their own algebras. Their meet \(h_j\) dominates both \(h\) and \(d_j\), whence
\[
        E_m(h_j)\ge\tfrac12(E_m(h)+d_j)\ge(2j)^{-1}e .
\]
The preceding argument now gives
\[
 \Tr h\le\Tr h_j=\Tr p_j+\Tr q_j-\Tr e
              \le\Tr p'+\Tr q'-\Tr e+2\Tr d_j .
\]
The reverse inequality in the limit follows from \(p'\vee q'\le e\). This proves \eqref{eq:meet} and the theorem.
\end{proof}

For \(X\) over \(U(M_0)\) and \(Y\) over \(U(M_1)\), take \(p\) to project onto \(\ker X\) and \(q\) onto \(\im Y\). The three ranks of \(XY,Xw,(1-w)Y\) are, respectively,
\[
 \Tr q-\Tr h,\quad \Tr w-\Tr(p\wedge w),\quad
 \Tr q-\Tr(q\wedge w).
\]
Thus \eqref{eq:free} is the analytic form of \eqref{eq:oneedge}. For example, when \(\B=\C\) and \(m=1\), the product has the smaller of the two ranks. Already for \(m=2\), taking \(X=(1,1)\) and \(Y=(1,-1)^{\mathsf T}\) shows why one needs all projections. Both costs vanish on the line \(\im Y=\ker X\), whereas neither coordinate line gives the minimum.

\section{Rational submodules and induction}\label{sec:fil}

Let \(A\) have discrete rank group. A \emph{rational} submodule of \(R_A^n\) is any right \(R_A\)-submodule. It is a summand and is finitely generated by Lemma~\ref{lem:grid}. An \emph{analytic} submodule of \(U_A^n\) is a finitely generated right \(U_A\)-submodule. It is generated by a projection over \(\N(A)\). We regard a rational submodule \(L\) as \(LU_A\) in operations with analytic modules. All rational dimensions in \(n\) coordinates belong to the finite set \([0,n]\cap\Lambda_K(A)\).

\subsection{A filtration by maximizers}
We give a formulation that will be used in both directions. Let \(C\le A\), and let \(S\le U_A^n\) be analytic. For \(0\le t\le1\) set
\[
   \phi_t(L)=|S\cap L|-t|L|,\qquad
   \Phi_t^C(S)=\sup_{L\le R_C^n}\phi_t(L),
\]
where intersections are taken over \(U_A\). The superscript specifies the group over which the competitors are rational. In the first application \(S\) itself comes from \(C\). In the second \(S\) is rational over \(A\), and it is important that we still optimize over \(C\).

\begin{lemma}\label{lem:flag}
There is a greatest maximizing module \(F_t^C(S)\). As \(t\) increases, these modules form a decreasing step function with finitely many jumps, continuous from the left on \((0,1]\). Writing \(F_t=F_t^C(S)\), one has
\begin{equation}\label{eq:int}
          \Phi_t^C(S)=\int_t^1 |F_u|\,du,\qquad
          |S|=\int_0^1 |F_u|\,du .
\end{equation}
Moreover \(F_1U_A\subseteq S\), and for small positive \(t\) one has \(S\subseteq F_tU_A\).
\end{lemma}
\begin{proof}
The two submodules \(S\cap L\) and \(S\cap L'\) have intersection \(S\cap L\cap L'\) and sum contained in \(S\cap(L+L')\). Thus
\begin{equation}\label{eq:super}
             \phi_t(L+L')+\phi_t(L\cap L')\ge\phi_t(L)+\phi_t(L').
\end{equation}
Only the dimensions of the competitors are known to be discrete. Put \(\sigma=\Phi_t^C(S)\) and choose the largest dimension \(j\) at which the supremum is \(\sigma\). There is \(\eta>0\) such that every larger competitor has value at most \(\sigma-\eta\), since only finitely many dimensions occur. Two distinct \(j\)-dimensional competitors with values greater than \(\sigma-\eta/3\) would have a sum of larger dimension and value greater than \(\sigma-2\eta/3\) by \eqref{eq:super}. Thus an approximating sequence of dimension \(j\) is eventually constant. The resulting maximizer contains every other maximizer since their sum is again optimal.

For \(s<t\) inequality \eqref{eq:super} gives
\[
 \phi_s(F_s+F_t)-\phi_s(F_s)
 \ge\phi_t(F_t)-\phi_t(F_s\cap F_t)
                  +(t-s)(|F_t|-|F_s\cap F_t|)\ge0 .
\]
Hence \(F_t\subseteq F_s\). Strict inclusions change dimension, so the chain is finite. The constant value immediately to the left of \(t\) is optimal at \(t\), by continuity of the objective and its supremum (both are \(n\)-Lipschitz). It must equal \(F_t\) by maximality. The supremum is piecewise linear with slope \(-|F_t|\) off the jumps. Its values at \(0,1\) are \(|S|,0\), which gives \eqref{eq:int}. At \(1\) the optimal overlap equals \(|F_1|\). The constant competitor just to the right of zero achieves overlap \(|S|\) at zero. This proves the inclusions.
\end{proof}

\begin{lemma}[Averaging]\label{lem:avg}
Let \(J\) be an analytic module over \(C\), and extend it to \(A\). Then
\begin{equation}\label{eq:avg}
                |J\cap S|\le\int_0^1 |J\cap F_t^C(S)|\,dt
\end{equation}
in either of the following two cases.
\begin{enumerate}
\item \(J\) is rational over \(C\).
\item For each \(t\in[0,1]\) no analytic \(C\)-competitor has value greater than \(\Phi_t^C(S)\).
\end{enumerate}
\end{lemma}
\begin{proof}
Continue the filtration by \(R_C^n\) to the left of \(0\) and by zero to the right of \(1\). At a jump \(a\) let \(L'\supset L''\) be the adjacent values. Both are optimal at \(a\), also at an endpoint. Compare \(L''\) with
\[
                              L''+(J\cap L').
\]
This comparison is legitimate in (i) by rationality and in (ii) by the assumed upper bound. By modularity the dimension increases by \(|J\cap L'|-|J\cap L''|\). The overlap with \(S\) increases by at least \(|J\cap L'\cap S|-|J\cap L''\cap S|\), as is seen by adding \(J\cap L'\cap S\) to \(L''\cap S\). Hence
\[
 |J\cap L'\cap S|-|J\cap L''\cap S|
       \le a\bigl(|J\cap L'|-|J\cap L''|\bigr).
\]
Sum over all jumps, including those at \(0\) and \(1\). The left side telescopes. Each drop of the decreasing function \(t\mapsto |J\cap F_t|\) contributes its size times its location to the integral. This proves \eqref{eq:avg}.
\end{proof}

\subsection{Compatibility}
\begin{definition}\label{def:compat}
An inclusion \(C\le A\), with \(\Lambda_K(A)\) discrete, is \emph{compatible} over \(K\) if for every \(n\), every analytic \(S\le U_C^n\) and every \(0<t<1\),
\begin{equation}\label{eq:compat}
                      \Phi_t^A(SU_A)=\Phi_t^C(S).
\end{equation}
\end{definition}
The left side is always at least the right side. Under equality the two filtrations agree after extension of scalars. Indeed \(F_t^C(S)R_A\) is then contained in \(F_t^A(SU_A)\), and the dimensions agree away from the finitely many break points by \eqref{eq:int}. Left continuity gives
\begin{equation}\label{eq:pass}
               F_t^A(SU_A)=F_t^C(S)R_A\qquad(0<t\le1).
\end{equation}
Conversely \eqref{eq:pass} implies \eqref{eq:compat} by integration.

The filtration also commutes with direct sums over one group. For \(S=S_1\oplus S_2\), intersect a rational competitor \(L\) with the first summand to get \(L_1\) and project to the second to get \(L_2\). Its dimension is the sum of theirs, and its overlap is at most the sum of their overlaps, by projecting \(L\cap S\). Direct sums of optimizers attain equality. The greatest optimizer is the direct sum of the greatest optimizers by the same dimension and left-continuity argument as in \eqref{eq:pass}.

\begin{proposition}[Descent to a subgroup]\label{prop:intersect}
If \(C\le A\) is compatible, then \(R_A\cap U_C=R_C\).
\end{proposition}
\begin{proof}
For \(x\in R_A\cap U_C\) let \(S=(1,x)^{\mathsf T}U_C\). Its extension is rational, of dimension one, so the optimum over \(A\) at any \(0<t<1\) is \(1-t\). A rational optimizer \(L\) over \(C\) must then satisfy
\[
       1-t=|L\cap S|-t|L|\le(1-t)|L\cap S|\le 1-t .
\]
Thus \(LU_C=S\). Projection onto the first coordinate induces an isomorphism \(L\to R_C\), since its kernel and cokernel have dimension zero. The preimage of \(1\) has second coordinate \(x\), as required.
\end{proof}

\section{A simultaneous cut at all edges}\label{sec:graph}

Cutting a graph one edge at a time would require a compatibility theorem for the groups obtained at intermediate steps. For the path \(A*_{E_1}B*_{E_2}C\) one would have to check compatibility of \(E_2\) in \(A*_{E_1}B\). Instead we put the two edges in the two coordinates of a column. Then the algebras on the two sides are
\[
     \N(A)\oplus\N(C)\qquad\text{and}\qquad M_2(\N(B)),
\]
and their common diagonal is \(\N(E_1)\oplus\N(E_2)\). A matrix entry at \(B\) may carry a vector from the coordinate for \(E_1\) to the coordinate for \(E_2\).

\subsection{The matrix algebra of a finite graph}
Consider a finite connected bipartite graph of groups with at least one edge. Write \(V_0,V_1\) for the two vertex classes, \(I\) for the set of geometric edges, and \(d=|I|\). Orient \(e\) from its endpoint \(v\in V_1\) to its endpoint \(u\in V_0\). Let \(I_v\) be the set of incident edges at a vertex \(v\), \(d_v=|I_v|\), and \(\iota_{v,e}:G_e\to G_v\) the incidence homomorphism. Parallel edges have separate coordinates. Choose a maximal tree. In the resulting presentation of \(G\) the stable letters satisfy
\[
   t_e\iota_{v,e}(g)t_e^{-1}=\iota_{u,e}(g)\quad(g\in G_e),
   \qquad t_e=1\quad(e\ \text{in the tree}).
\]
Every graph can be made bipartite by inserting at the midpoint of each edge a vertex with that edge group and identity inclusions on its side. For a loop this gives two distinct parallel edges. Subdivision preserves the fundamental group. It also preserves the hypotheses on the rank groups and on compatibility, because the new vertex groups are edge groups and the new inclusions are isomorphisms.

Use \(I\) as the matrix coordinates and write \(J=\mathrm{diag}(t_e)_{e\in I}\). Inside \(M_d(\N(G))\), with its trace \(\Tr_G/d\), set
\begin{equation}\label{eq:packed}
 M_0=\bigoplus_{u\in V_0}M_{d_u}(\N(G_u)),\qquad
 M_1=J\left(\bigoplus_{v\in V_1}M_{d_v}(\N(G_v))\right)J^* .
\end{equation}
A block for \(v\) occupies the positions \(I_v\times I_v\). The partitions of \(I\) used on the two sides are generally different. The diagonal copy of
\(\mathcal B=\bigoplus_{e\in I}\N(G_e)\) uses the left endpoint embedding at each \(e\), and the stable-letter relations give the same copy from the right. Its trace-preserving conditional expectation discards off-diagonal entries and takes the subgroup expectation at each diagonal entry.

\begin{lemma}[The two block algebras]\label{lem:packing}
The algebras in \eqref{eq:packed} are free over \(\mathcal B\). The corresponding block rings over the vertex group rings generate \(M_d(K[G])\).
\end{lemma}
\begin{proof}
For freeness, regard the matrix coordinates as points in the interiors of edges. An elementary block entry from \(f\) to \(e\) through \(u\in V_0\) is \(gE_{ef}\), with \(g\in G_u\) and \(E_{ef}\) a matrix unit. Through \(v\in V_1\) it is \(t_eg t_f^{-1}E_{ef}\), \(g\in G_v\). Both are the group elements read on the corresponding paths, after closing them by the chosen tree paths. More explicitly, on further subdivision at these interior points take a maximal tree containing every half-edge on the \(V_0\) side, and both halves of every original tree edge. The half-edge left over at a nontree edge then carries exactly \(t_e\), in the orientation used above.

An off-diagonal block entry passes through a vertex by two different edges. A centered diagonal entry is a sum of entries which return by the same edge but have intervening group label outside its incidence subgroup. In either case the path is reduced at that vertex. In an alternating product the two passages meeting at an interior point use opposite ends of its edge. There is no cancellation there either. Noncomposable entries multiply to zero. A remaining diagonal entry is a reduced path of positive length based at the interior point, and Bass--Serre normal form prevents its value from lying in the group \(G_e\) of that point \cite[Chapter~I, \S5]{Serre}. Its edge expectation is zero. This proves freeness for the complex group algebras. Bounded \(L^2\)-approximation and subtraction of the expectation extend it to \(M_0,M_1\) because products of uniformly bounded approximants converge in \(L^2\) by telescoping.

For generation, two tree edges with a common endpoint are joined by ordinary matrix units on the appropriate side, since their letters are \(1\). Tree edges form a connected set under such moves. Every nontree edge is joined by ordinary matrix units to a tree edge at its \(V_0\) endpoint. Thus all ordinary matrix units are generated. Every vertex group occurs untwisted in a diagonal coordinate at an incident tree edge. For a nontree edge \(e\), choose a tree edge \(f\) at its \(V_1\) endpoint. The right-hand block contains \(t_eE_{ef}\) and \(t_e^{-1}E_{fe}\). Transporting these entries by ordinary matrix units gives the stable letters and their inverses on each diagonal coordinate. These elements generate \(M_d(K[G])\).
\end{proof}

\subsection{Rational attainment}
We keep the notation for the finite bipartite graph and assume that every vertex rank group is discrete. Let \(m\ge1\). For every \(u\in V_0\) let \(P_u\) be a rational submodule of \(R_{G_u}^{md_u}=\bigoplus_{e\in I_u}R_{G_u}^m\), and for every \(v\in V_1\) let \(Q_v\) be a rational submodule of \(R_{G_v}^{md_v}=\bigoplus_{e\in I_v}R_{G_v}^m\). In \(md\) coordinates \(J\) denotes its amplification by \(I_m\). In \(U_G^{md}=\bigoplus_{e\in I}U_G^m\) consider the modules
\[
 P=\bigoplus_{u\in V_0}P_uU_G,\qquad Q=J\Bigl(\bigoplus_{v\in V_1}Q_vU_G\Bigr).
\]
Their projections belong to \(M_m(M_0)\) and \(M_m(M_1)\), respectively.

An \emph{edge tuple} \(W=(W_e)_{e\in I}\) consists of analytic modules \(W_e\subseteq U_{G_e}^m\). It is \emph{rational} if every \(W_e\) is given by a rational module, that is, by a submodule of \(R_{G_e}^m\). At a vertex \(v\) we put
\[
 W(v)=\bigoplus_{e\in I_v}\iota_{v,e}(W_e)\,U_{G_v}\subseteq U_{G_v}^{md_v}.
\]
For a rational tuple \(L\) we write
\[
 L(v)=\bigoplus_{e\in I_v}\iota_{v,e}(L_e)R_{G_v}\subseteq R_{G_v}^{md_v},
\]
using the same notation for its analytic extension when measuring dimensions.
The tuple also defines the submodule \(\bigoplus_e\iota_{u,e}(W_e)U_G\) of \(U_G^{md}\), where \(u\) is the endpoint of \(e\) in \(V_0\). It is equal to \(J\bigl(\bigoplus_vW(v)U_G\bigr)\) because of the relations \(t_e\iota_{v,e}(g)=\iota_{u,e}(g)t_e\). We denote it by \(W\), too. Its dimension is \(|W|=\sum_e|W_e|\), and
\begin{equation}\label{eq:local}
 |P\cap W|=\sum_{u\in V_0}|P_u\cap W(u)|,\qquad |Q\cap W|=\sum_{v\in V_1}|Q_v\cap W(v)| .
\end{equation}
All dimensions over \(G\) in this section are unnormalized, so \(|U_G^{md}|=md\). The \emph{balance} of an edge tuple is
\[
 \beta(W)=|P\cap W|+|Q\cap W|-|W| .
\]
Since \((P\cap W)+(Q\cap W)\subseteq W\), modularity of the dimension gives
\begin{equation}\label{eq:balance}
 \beta(W)\le|P\cap Q\cap W|\le|P\cap Q| .
\end{equation}

\begin{theorem}[Rational attainment]\label{thm:attain}
Suppose that all edge inclusions of the finite bipartite graph are compatible over \(K\). Then
\[
 |P\cap Q|=\max_L\beta(L),
\]
where \(L\) runs through the rational edge tuples. More precisely, there is an analytic edge tuple \(W\) with \(\beta(W)=|P\cap Q|\), and for every such \(W\) the rational tuples
\[
 F_t=\bigl(F^{G_e}_t(W_e)\bigr)_{e\in I}
\]
satisfy \(\beta(F_t)=|P\cap Q|\) for every \(t\in(0,1]\).
\end{theorem}
\begin{proof}
Let \(p\in M_m(M_0)\) and \(q\in M_m(M_1)\) be the projections onto \(P\) and \(Q\). By Lemma~\ref{lem:packing} we can apply Theorem~\ref{thm:analytic} to \(p,q\). The projections in \(M_m(\mathcal B)\) correspond to the analytic edge tuples. Multiply the trace identity by \(d\) to pass from the trace state on the block algebra to the expanded trace. For \(X=1-p\) and \(Y=q\) the cost of \(W\) is \(|W|-|P\cap W|+|Q|-|Q\cap W|=|Q|-\beta(W)\), and the least cost is \(\rk_G((1-p)q)=|Q|-|P\cap Q|\). So there is an analytic tuple \(W\) with \(\beta(W)=|P\cap Q|\).

Fix such a tuple \(W\) and a vertex \(u\in V_0\). The module \(W(u)\) is the direct sum of the modules \(\iota_{u,e}(W_e)U_{G_u}\), \(e\in I_u\). The edge inclusions are compatible. So \eqref{eq:pass} and the direct sum property show that
\begin{equation}\label{eq:samefilt}
 F^{G_u}_t(W(u))=\bigoplus_{e\in I_u}\iota_{u,e}\bigl(F^{G_e}_t(W_e)\bigr)R_{G_u}=F_t(u)
\end{equation}
for all \(t\in(0,1]\). In the same way \(F^{G_v}_t(W(v))=F_t(v)\) for \(v\in V_1\), \emph{with the same edge tuple} \(F_t\). We apply the averaging inequality, Lemma~\ref{lem:avg}(i), at every vertex and add the results. By \eqref{eq:local},
\[
 |P\cap W|\le\int_0^1|P\cap F_t|\,dt,\qquad |Q\cap W|\le\int_0^1|Q\cap F_t|\,dt .
\]
Equation~\eqref{eq:int} at every edge gives \(|W|=\int_0^1|F_t|\,dt\). Therefore
\[
 |P\cap Q|=\beta(W)\le\int_0^1\beta(F_t)\,dt .
\]
By \eqref{eq:balance} the integrand is at most \(|P\cap Q|\). So it is equal to \(|P\cap Q|\) for almost every \(t\), and by continuity from the left it is equal to \(|P\cap Q|\) for every \(t\in(0,1]\).
\end{proof}

\begin{corollary}\label{cor:extreme}
Under the hypotheses of Theorem~\ref{thm:attain}, the least and the greatest optimal analytic edge tuples are rational.
\end{corollary}
\begin{proof}
Take the least tuple \(W\) supplied by Theorem~\ref{thm:analytic}. Its tuple \(F_1\) is contained in it by Lemma~\ref{lem:flag}, and optimal by Theorem~\ref{thm:attain}. Thus \(W=F_1\) after extension. For the greatest tuple take complements. With subscripts indicating the two fixed modules, modularity gives
\[
 \beta_{P^\perp,Q^\perp}(W^\perp)=\beta_{P,Q}(W)+md-|P|-|Q|.
\]
Orthogonal complementation preserves rationality, reverses order and identifies the two optimization problems.
\end{proof}

\subsection{The rank and the projective class}
Let \(X\) be a matrix of size \(a\times m\) over the block algebra \(\bigoplus_uM_{d_u}(R_{G_u})\), and let \(Y\) be a matrix of size \(m\times b\) over the block algebra \(J\bigl(\bigoplus_vM_{d_v}(R_{G_v})\bigr)J^*\). Let \(X_u\) and \(Y_v\) be the local matrices, before the stable letters are inserted. They have sizes \(ad_u\times md_u\) and \(md_v\times bd_v\).

\begin{corollary}\label{prop:attain}
If all edge inclusions are compatible over \(K\), then, with the unnormalized rank of the expanded matrix,
\[
 \rk_G(XY)=\min_L\Bigl\{\sum_{u\in V_0}|X_uL(u)|+\sum_{v\in V_1}\bigl|\im(\pi_vY_v)\bigr|\Bigr\},
\]
where \(L\) runs through the rational edge tuples and \(\pi_v\) is the projection from \(R_{G_v}^{md_v}\) onto \(R_{G_v}^{md_v}/L(v)\).
\end{corollary}
\begin{proof}
Let \(P_u=\ker X_u\) and \(Q_v=\im Y_v\). These are rational modules, and \(P=\ker X\), \(Q=\im Y\). So \(\rk_G(XY)=|Q|-|P\cap Q|\). For a rational tuple \(L\) we have \(|X_uL(u)|=|L(u)|-|P_u\cap L(u)|\) and \(|\im(\pi_vY_v)|=|Q_v|-|Q_v\cap L(v)|\). By \eqref{eq:local} the sum in the corollary is \(|Q|-\beta(L)\). Apply Theorem~\ref{thm:attain}.
\end{proof}

\begin{theorem}[Permanence]\label{thm:perm}
Suppose that every vertex group of a graph of groups has discrete rank group and that every edge inclusion is compatible. For the fundamental group \(G\),
\begin{equation}\label{eq:ranksum}
                        \Lambda_K(G)=\sum_v\Lambda_K(G_v).
\end{equation}
If the sum is discrete, the map
\begin{equation}\label{eq:kzero}
                        \bigoplus_v K_0(R_{G_v})\longrightarrow K_0(R_G)
\end{equation}
is surjective. The sum in \eqref{eq:ranksum} consists of finite sums, also for infinite graphs.
\end{theorem}
\begin{proof}
We give the matrix operations since they will be used over a different ring in the next section. First let the graph be finite with at least one edge and use its bipartite subdivision. Put a rectangular \(K[G]\)-matrix \(M\) in a single corner by replacing every entry \(x\) with \(xE_{ff}\) for one fixed edge \(f\). On expansion this just pads \(M\) by zero rows and columns, up to permutations. In particular its rank is unchanged.

By Lemma~\ref{lem:packing} each entry is a sum of words in the two block rings. Split one word at a multiplication and write the matrix as \(B+UV\) where \(U,V\) have only one nonzero entry each. The identity
\[
 \begin{pmatrix}1&-U\\0&1\end{pmatrix}
 \begin{pmatrix}B&U\\-V&1\end{pmatrix}
 \begin{pmatrix}1&0\\V&1\end{pmatrix}
 =\begin{pmatrix}B+UV&0\\0&1\end{pmatrix}
\]
removes one multiplication from the expressions in the middle matrix. Iteration gives a stabilized sum \(A_0+A_1=[\,A_0\ I\,]\binom{I}{A_1}=XY\) with \(X,Y\) over the respective block rings. Each identity added in the block ring adds \(d\) to the expanded rank. By Corollary~\ref{prop:attain} and Lemma~\ref{lem:grid}, \(\rk_G M\) belongs to the sum of the vertex rank groups. Any new midpoint group is a subgroup of an original vertex group, so it adds nothing to the sum.

For an infinite graph, a finite family of words uses only a finite connected subgraph once we include the paths in a chosen maximal tree joining the vertices involved to a base vertex. Its fundamental group embeds by normal form and computes the same ranks. A graph without edges gives the assertion directly. The reverse inclusion in \eqref{eq:ranksum} follows by induction of ranks from vertex groups.

Suppose now that the sum is discrete, so \(D=R_G\) is semisimple Artinian. For an attaining tuple of Corollary~\ref{prop:attain}, assemble its orthogonal projections into a matrix \(a\). The projection is in both vertex block rings over the regular closures, by the edge relations. Factor \(XY\) as
\begin{equation}\label{eq:factor}
 z\longmapsto (XaYz,(1-a)Yz)
 \longmapsto XaYz+X(1-a)Yz .
\end{equation}
The middle module is \(\im(Xa)\oplus\im((1-a)Y)\) over \(D\). Its two parts are induced from vertex modules, with conjugation by the diagonal of stable letters on the second side. By the minimum formula its dimension is precisely \(\rk_G(XY)\). Hence the first map is onto the middle module and the second is injective on it, by additivity and faithfulness. Thus the image class of \(XY\) comes from the vertices.

Removing the stabilizing identities subtracts copies of \([D]\), itself a vertex class. A subdividing vertex contributes through either of its endpoints by transitivity of induction. The finite-subgraph argument therefore gives the assertion for the image class of every group-ring matrix. Finally any finite projective is the image of an idempotent over \(D\), so \eqref{eq:classes} completes the proof.
\end{proof}

\begin{corollary}\label{cor:den}
If the vertex groups in Theorem~\ref{thm:perm} satisfy the strong Atiyah conjecture and \(d(G)<\infty\), then \(\Lambda_K(G)=d(G)^{-1}\Z\). If every vertex group also satisfies the algebraic conjecture, so does \(G\).
\end{corollary}
\begin{proof}
Every finite subgroup fixes a vertex of the Bass--Serre tree, so the least common multiple of the vertex denominators is \(d(G)\). The sum of the corresponding subgroups of \(\Q\) is \(d(G)^{-1}\Z\), by B\'ezout's identity applied to a finite subfamily realizing the least common multiple. Compose \eqref{eq:kzero} with the vertex surjections from finite subgroups.
\end{proof}

\section{Localization from an exact factorization}\label{sec:loc}

The equality of dimensions in \eqref{eq:factor} has a consequence for arbitrary rings receiving a map from the group algebra. We first isolate the algebraic argument. Throughout this section the maps are unital, and a universal localization is a localization in the category of rings, with no involution required of the target.

\subsection{An inverse test}
Suppose \(B\to D=R_G\) is a homomorphism of rings with involution whose image contains \(K[G]\). Write \(\Omega\) for the square matrices over \(B\) which become invertible over \(U_G\). A square matrix over \(D\) invertible over \(U_G\) has inverse in \(D\), given by its Moore--Penrose inverse. There is therefore a canonical map
\[
                    f:S=B_\Omega\longrightarrow D .
\]
The involution extends to \(S\) since \(\Omega\) is closed under adjoints. Equivalently, in the presentation adjoining the entries of two-sided inverse matrices, take the adjoint of each such inverse to be the inverse of the adjoint.

\begin{lemma}\label{lem:invert}
Every matrix over \(S\) can be written as \(VQ^{-1}W\), with \(V,W\) over \(B\) and \(Q\in\Omega\). A square matrix over \(S\) whose image under \(f\) is invertible over \(D\) is invertible over \(S\).
\end{lemma}
\begin{proof}
Identity denominators and coordinate selectors give the generators. Direct sums of denominators represent sums, and the upper right block of
\[
 \begin{pmatrix}Q_1&-W_1V_2\\0&Q_2\end{pmatrix}^{-1}
\]
is \(Q_1^{-1}W_1V_2Q_2^{-1}\), giving products. Matrices can be assembled entry by entry. If a square \(VQ^{-1}W\) becomes invertible, then
\begin{equation}\label{eq:border}
                     \begin{pmatrix} Q&W\\ V&0\end{pmatrix}
\end{equation}
belongs to \(\Omega\) by Schur elimination in \(D\). The same elimination in \(S\) proves the assertion.
\end{proof}

\begin{lemma}[Factorization criterion]\label{lem:criterion}
Suppose that every rectangular matrix \(M\) over \(B\) admits a factorization over \(S\) of the form
\begin{equation}\label{eq:lift}
 \begin{gathered}
       \diag(M,I_s,0)\ \sim\ FL,\qquad \rk_G f(e)=\rk_G f(M)+s,\\
       F=Fe,\qquad L=eL,\qquad e=e^*=e^2\in M_l(S).
 \end{gathered}
\end{equation}
Here \(M\) on the left denotes its image in \(S\), the zero block may be rectangular, and \(\sim\) denotes invertible row and column operations. Then \(f\) is an isomorphism.
\end{lemma}
\begin{proof}
First we show that matrices over \(B\) acquire inner inverses over \(S\). In \(D\), \(f(F)\) is injective on \(f(e)D^l\) and \(f(L)\) surjects onto it. Indeed the composition has rank equal to the dimension of this module, and dimension is faithful. It follows that
\[
                     F^*F+1-e,\qquad LL^*+1-e
\]
become invertible in \(D\). On the \(f(e)\)-corner this follows from \(\ker T^*T=\ker T\) and \((\im T)^\perp=\ker T^*\) for affiliated matrices, and on the complement both matrices act as the identity. By Lemma~\ref{lem:invert} they are invertible in \(S\). Consequently
\[
             F'=(F^*F+1-e)^{-1}F^*,\qquad
             L'=L^*(LL^*+1-e)^{-1}
\]
satisfy \(F'F=LL'=e\) in \(S\). Thus \(L'F'\) is an inner inverse of \(FL\). Undo the elementary equivalence in \eqref{eq:lift} and take the block corresponding to \(M\).

For an arbitrary \(Z=VQ^{-1}W\) over \(S\), \eqref{eq:border} has an inner inverse by the preceding paragraph. Over \(S\) it is equivalent to \(\diag(Q,-Z)\), so \(Z\) also has an inner inverse. We have proved regularity before knowing that \(f\) is injective.

If \(f(Z)=0\) and \(ZNZ=Z\), then \(1-ZN\) maps to the identity and so is invertible by Lemma~\ref{lem:invert}. But \((1-ZN)Z=0\), whence \(Z=0\). Finally the image of \(f\) is a regular subring of \(U_G\), closed under adjoints and containing \(K[G]\). By the characterization in Section~\ref{sec:prelim} it contains the entire \(*\)-regular closure.
\end{proof}

\subsection{Two choices of source ring}
Fix a maximal tree in a graph of groups. Let \(B_{\Gamma}\) be the ring with the vertex rings \(R_{G_v}\), invertible oriented edge letters and the graph relations. Opposite letters are inverses, tree letters are \(1\), and each edge letter identifies by conjugation the two images of \emph{all} of \(R_{G_e}\). The coefficient fields are identified. There is a natural involution with unitary edge letters and a map \(B_\Gamma\to R_G\). We do not assume injectivity of this map.

The source ring \(B\) will be one of the following two.
\begin{enumerate}
\item \emph{Relative case}: \(B=B_\Gamma\).
\item \emph{Absolute case}: \(B=K[G]\), under the hypothesis that \(\loc{G_v}\to R_{G_v}\) is an isomorphism at every vertex.
\end{enumerate}
In both cases \(\Omega\) is the set of square matrices over \(B\) invertible in \(U_G\), and \(f:S=B_\Omega\to D=R_G\) is the canonical map. No hypothesis is made on the localizations at the edge groups. The next lemma is what replaces it.

\begin{lemma}[Agreement on the edge rings]\label{lem:agree}
\begin{enumerate}
\item Let \(H\) be a group and \(S\) any ring with involution. Two unital homomorphisms \(R_H\to S\) that preserve adjoints and agree on \(K[H]\) are equal.
\item In both cases above there are homomorphisms \(\psi_v:R_{G_v}\to S\), one for each vertex, which preserve adjoints, extend the natural map on \(K[G_v]\), and lift the inclusion, so that \(f\psi_v\) is the inclusion of \(R_{G_v}\) in \(D\). Let \(e\) be an edge with incidence maps \(\iota:G_e\to G_u\) and \(\iota':G_e\to G_v\), and let its letter satisfy \(t_e\iota'(g)t_e^{-1}=\iota(g)\) for \(g\in G_e\). Then
\begin{equation}\label{eq:agree}
      \psi_u(\iota(x))=t_e\,\psi_v(\iota'(x))\,t_e^{-1}\qquad(x\in R_{G_e}).
\end{equation}
\end{enumerate}
\end{lemma}
\begin{proof}
For (i) recall that the Moore--Penrose inverse \(b\) of a matrix \(a\) satisfies
\[
             aba=a,\quad bab=b,\quad (ab)^*=ab,\quad (ba)^*=ba .
\]
These identities determine \(b\) uniquely in the matrices over an arbitrary ring with involution. Indeed let \(c\) be a second solution. Then \(ab=(ac)(ab)\) and \(ac=(ab)(ac)\). Taking adjoints in the first equation gives \(ab=(ab)(ac)=ac\). In the same way \(ba=ca\). Hence \(b=bab=bac=cac=c\). A homomorphism preserving adjoints carries solutions to solutions. So if two such homomorphisms agree on the entries of a matrix over \(R_H\), they agree on the entries of its Moore--Penrose inverse. By definition \(R_H\) is obtained from \(K[H]\) by ring operations, adjoints and entries of Moore--Penrose inverses. This proves (i).

In the relative case the maps \(\psi_v\) and \eqref{eq:agree} are part of the construction of \(B_\Gamma\). In the absolute case the natural map \(K[G_v]\to S\) inverts \(\Sigma_{G_v}\), because subgroup inclusion preserves ranks and so \(\Sigma_{G_v}\subseteq\Omega\). By hypothesis it extends uniquely to \(\psi_v:R_{G_v}\to S\). The map \(x\mapsto\psi_v(x^*)^*\) is another such extension, so \(\psi_v\) preserves adjoints. Both \(f\psi_v\) and the inclusion of \(R_{G_v}\) in \(D\) extend the inclusion of \(K[G_v]\), so they are equal by uniqueness of the extension to \(D\). Finally \(t_e\) is unitary in \(S\). Therefore the two sides of \eqref{eq:agree} are homomorphisms of \(R_{G_e}\) that preserve adjoints. They agree on \(K[G_e]\) by the relation for \(t_e\) in \(G\). By (i) they are equal.
\end{proof}

\pagebreak[3]
\begin{theorem}\label{thm:loc}
Under the hypotheses of Theorem~\ref{thm:perm}, with the sum in \eqref{eq:ranksum} discrete, the following hold.
\begin{enumerate}
\item The map \((B_{\Gamma})_\Omega\to R_G\) is an isomorphism, where \(\Omega\) consists of the square matrices over \(B_{\Gamma}\) invertible in \(U_G\).
\item If \(\loc{G_v}\to R_{G_v}\) is an isomorphism at every vertex, then \(\loc{G}\to R_G\) is an isomorphism.
\end{enumerate}
\end{theorem}
\begin{proof}
Part (i) is the relative case and part (ii) the absolute case. We treat them together and use the maps \(\psi_v\) of Lemma~\ref{lem:agree}.

Now take a matrix \(M\) over \(B\). Work first in a finite graph. Subdivision presents the same graph ring, since one may set one of the two new letters equal to \(1\) and eliminate the midpoint ring using its identity incidence map. More explicitly, keep both halves of tree edges and one half of each other edge in the subdivided maximal tree. The one remaining letter represents the old letter or its inverse. The ring at a midpoint is mapped to \(S\) through an end of the edge to which it is joined by the letter \(1\). At the other half of the edge the required relation is \eqref{eq:agree}. The block generation proof of Lemma~\ref{lem:packing} uses just the graph relations and matrix units. Hence it works verbatim in \(M_d(B_\Gamma)\) with the vertex rings in place of the group algebras, as well as in \(M_d(K[G])\) with the vertex group algebras.

Carry out the corner insertion and linearization of Theorem~\ref{thm:perm} over \(B\). The result \(XY\) has vertex blocks which can be read in the vertex regular rings. Over \(D\), choose a minimizing edge tuple for this product by Corollary~\ref{prop:attain}. The corresponding projection \(a\) has a common lift in the two block presentations over \(S\), by Lemma~\ref{lem:agree}. Let \(e_0,e_1\) be the image projections of \(Xa\) and \((1-a)Y\), respectively, computed over the two vertex block rings, and mapped to \(S\). Conjugate the second family by the stable-letter diagonal as in \eqref{eq:packed}. Put
\[
        e=\diag(e_0,e_1),\qquad
        L=\binom{XaY}{(1-a)Y},\qquad F=[\,I\ X\,]e .
\]
Then \(eL=L\) by the vertex identities and \(FL=XY\) in \(S\). In \(D\), the dimension of the image of \(e\) is exactly the rank of \(XY\) by \eqref{eq:factor}. This is \eqref{eq:lift}, where \(s\) counts expanded identity coordinates. None of these equalities in \(S\) has been inferred from equality in \(D\).

If the graph is infinite, choose expressions for the entries of \(M\) and a finite connected subgraph containing all the required tree paths. The factorizations in the vertex rings and the elementary identities map to the full ring. The ranks used to choose the tuple and to evaluate its cost are unchanged by subgroup inclusion. For a single vertex with no edges the assertion is immediate by regularity in (i) and by hypothesis in (ii). Lemma~\ref{lem:criterion} now proves both claims.
\end{proof}

\begin{corollary}\label{cor:tor}
With \(B=B_\Gamma\) as in Theorem~\ref{thm:loc}, one has
\[
                        \Tor_1^B(U_G,U_G)=0 .
\]
In particular this gives the vanishing in \cite[Conjecture~7.1]{SP} for amalgams with discrete vertex rank groups and compatible edge inclusions.
\end{corollary}
\begin{proof}
Put \(D=R_G=B_\Omega\). A right \(B\)-module extends to \(D\) exactly when each matrix in \(\Omega\) acts bijectively on rows of the appropriate length. The entries of the inverse maps give the action of the formal inverse entries. Such a structure is unique and every \(B\)-linear map between these modules is \(D\)-linear, by intertwining inverses. This condition is closed under extensions by the short five lemma applied to rows. Thus any extension over \(B\) of two right \(D\)-modules splits, since \(D\) is semisimple. For a left \(D\)-module \(Y\), its character module \(Y^+=\Hom_{\Z}(Y,\Q/\Z)\) is a right \(D\)-module. For a right \(D\)-module \(X\), tensor--Hom adjunction on a projective resolution gives
\[
              \Tor_1^B(X,Y)^+\simeq\Ext_B^1(X,Y^+)=0 .
\]
The group \(\Q/\Z\) is an injective cogenerator. Take \(X=Y=U_G\) with the indicated actions. For an amalgam the sum of two discrete rank groups containing \(1\) is discrete and \(B=R_A*_{R_C}R_{A'}\).
\end{proof}

\section{Testing an inclusion by centralizing letters}\label{sec:der}

Fix an inclusion \(C\le A\) with \(\Lambda_K(A)\) discrete. Our task is to verify compatibility without imposing any finiteness assumption on \(C\). For positive integers \(p,q\) set
\[
 H=\test_{p,q}(A,C)=
  \langle A,x_{ij}\ (1\le i\le p,\ 1\le j\le q)
                 \mid [x_{ij},c]=1\ (c\in C)\rangle .
\]
There are \(pq\) loops at the vertex \(A\), with both incidences of each loop given by \(C\le A\). Equivalently,
\begin{equation}\label{eq:semidirect}
       H=F\big((A/C)\times\{1,\ldots,p\}\times\{1,\ldots,q\}\big)\rtimes A ,
\end{equation}
where \(F(X)\) denotes the free group on a set \(X\), and \(A\) acts on the first coordinate by left translation. The generator indexed by \((aC,i,j)\) corresponds to \(ax_{ij}a^{-1}\). The relations make this assignment well defined and give inverse maps between the two presentations.

For a rational module \(P\le R_A^n\) consider the right \(U_H\)-linear map
\[
      T:(PU_H)^q\longrightarrow(U_H^n)^p,\qquad
                     (Tv)_i=\sum_{j=1}^q x_{ij}v_j .
\]
We will show that compatibility is equivalent to the following identity for all \(P,n,p,q\)
\begin{equation}\label{eq:test}
       \dim_H\ker T=
          \max_{W\le R_C^n}\{q|P\cap W|-p|W|\}.
\end{equation}
On the right the intersection is measured over \(A\). The inequality \(\ge\) holds for every inclusion. In fact, for \emph{any} analytic \(C\)-module \(J\), the restriction of \(T\) to \(q\) copies of the extension of \(P\cap J\) takes values in \(p\) copies of \(JU_H\), since each letter commutes with \(U_C\). Thus
\begin{equation}\label{eq:weak}
                    q|P\cap J|-p|J|\le\dim_H\ker T .
\end{equation}
No discreteness hypothesis on \(H\) is needed for this inequality.

\subsection{Differentiating the relations}
Write \(D=R_H,\ E=R_C\). The bimodule \(D\otimes_E D\) has left action on the first factor and right action on the second. The tensor product is algebraic.

\begin{lemma}\label{lem:exact}
Suppose \(\Lambda_K(H)\) is discrete and there are derivations
\begin{equation}\label{eq:der}
 \partial_{ij}:D\longrightarrow D\otimes_E D,\qquad
 \partial_{ij}(R_A)=0,\qquad
 \partial_{ij}(x_{kl})=\delta_{ik}\delta_{jl}(1\otimes1).
\end{equation}
Then \eqref{eq:test} holds for every \(P\) and \(n\).
\end{lemma}
\begin{proof}
We work over \(D\). The rings \(E,R_A,D\) are semisimple by Lemma~\ref{lem:grid}. Write \(V=PD\), \(Y=T(V^q)\) and let \(\epsilon_i:D^n\to(D^n)^p\) insert a column into block \(i\). Define
\begin{equation}\label{eq:W}
         W=\{w\in E^n:\epsilon_i w\in Y\text{ for every }i\}.
\end{equation}
It is a right \(E\)-submodule, and \((WD)^p\subseteq Y\). We claim that
\begin{equation}\label{eq:preimage}
             v\in V^q,\ Tv\in(WD)^p\quad\Longrightarrow\quad
                          v\in(WD)^q .
\end{equation}
This says that every preimage of the part of \(Y\) in \eqref{eq:W} already lies over the same edge module.

Fix such a \(v\) and put \(\partial=\partial_{ij}\). If a column \(u\) is fixed by an idempotent \(b\) with \(\partial b=0\), then \(\partial u=b\,\partial u\). Apply this twice, to idempotents over \(R_A\) for \(V\) and over \(E\) for \(WD\). It gives
\[
      \partial v\in V^q\otimes_E D,\qquad
      \partial(Tv)\in(WD)^p\otimes_E D .
\]
Here we identify \(D^s\otimes_E D\) with \((D\otimes_E D)^s\). All the indicated inclusions survive tensoring since \(E\) is semisimple. The product rule now yields
\begin{equation}\label{eq:slice}
       \epsilon_i(1\otimes v_j)=\partial(Tv)-T\partial v
                       \ \in\ Y\otimes_E D ,
\end{equation}
where \(1\otimes v_j\) is formed entrywise.

Let \(\lambda:{}_E D\to {}_E E\) be \emph{left} \(E\)-linear. Applying \(1\otimes\lambda\) and then \(Y\otimes_E E\simeq Y\) shows \(\epsilon_i\lambda(v_j)\in Y\). This holds for every \(i\), so \(\lambda(v_j)\in W\). The left \(E\)-span of the entries of \(v_j\) is finite projective and a summand of \({}_E D\). Extend a finite dual basis of this summand by zero on a complement. For suitable \(d_l\in D\) and left \(E\)-linear maps \(\lambda_l\) one gets
\[
                             v_j=\sum_l\lambda_l(v_j)d_l .
\]
The coefficients are on the right, as required. This proves \eqref{eq:preimage}.

Conversely the letters commute with \(E\), so \(T\) sends \((V\cap WD)^q\) into \((WD)^p\). By \eqref{eq:preimage} and \((WD)^p\subseteq Y\) the restriction is onto and its kernel is the full kernel. We have an exact sequence
\[
      0\longrightarrow\ker(T|_{V^q})
       \longrightarrow(V\cap WD)^q
       \xrightarrow{\,T\,}(WD)^p\longrightarrow0 .
\]
It splits over \(D\), and its extension to \(U_H\) computes the original nullity. Hence this particular \(W\) gives equality in \eqref{eq:weak}, proving \eqref{eq:test}.
\end{proof}

\begin{lemma}\label{lem:tri}
The derivations \eqref{eq:der} exist in either of the following circumstances.
\begin{enumerate}
\item Both \(K[A]\to R_A\) and \(K[H]\to D\) are the universal localizations at their respective sets \(\Sigma\).
\item The map from the graph ring \(B_\Gamma\) of the one-vertex presentation of \(H\) to \(D\) is its universal localization at the matrices invertible in \(U_H\).
\end{enumerate}
\end{lemma}
\begin{proof}
Fix \(i,j\) and form the triangular ring
\[
                       \begin{pmatrix}D&D\otimes_E D\\0&D\end{pmatrix}.
\]
Send the base to the diagonal, and each \(x_{kl}\) to the matrix with both diagonal entries \(x_{kl}\) and upper entry \(\delta_{ik}\delta_{jl}(1\otimes1)\). These matrices are invertible. The relations with \(E\) hold since \(c\otimes1=1\otimes c\) for \(c\in E\). This gives a homomorphism on \(K[H]\) in (i) and on the graph ring in (ii). Every required matrix maps to an invertible one, by grouping its two diagonal blocks and using their invertibility over \(D\). The homomorphism extends to \(D\). Both diagonal maps are the identity by uniqueness of extension. In (i) the restriction to \(R_A\) is diagonal by uniqueness at \(A\), and in (ii) it is diagonal by construction. The upper entry gives the desired derivation.
\end{proof}

\subsection{Reversing the averaging argument}
\begin{theorem}[Subgroup criterion]\label{thm:test}
An inclusion \(C\le A\) with discrete \(\Lambda_K(A)\) is compatible if and only if \eqref{eq:test} holds for every \(P,n,p,q\). For sufficiency it is enough to use \(p/q\) in a dense subset of \((0,1)\), with one pair representing each such ratio.
\end{theorem}
\begin{proof}
Suppose first that the inclusion is compatible. Theorem~\ref{thm:perm} at the single vertex gives \(\Lambda_K(H)=\Lambda_K(A)\). Theorem~\ref{thm:loc}(i) and Lemmas~\ref{lem:tri}(ii) and~\ref{lem:exact} prove \eqref{eq:test}.

Conversely fix \(P\) and divide \eqref{eq:weak} by \(q\). By \eqref{eq:test} we obtain
\[
                       |P\cap J|-u|J|\le\Phi_u^C(P)
\]
at the indicated ratios \(u=p/q\), hence everywhere on \([0,1]\) by continuity. Thus Lemma~\ref{lem:avg}(ii) applies with \(S=P\) and every analytic \(J\) over \(C\). Set \(L_u=F_u^C(P)\). For \(0<t<1\), \eqref{eq:int} gives
\[
 \begin{split}
       |P\cap J|-t|P|
        &\le\int_0^1\bigl(|J\cap L_u|-t|L_u|\bigr)\,du\\
        &\le\Phi_t^C(J).
 \end{split}
\]
Now maximize over rational \(P\) over \(A\). This proves \(\Phi_t^A(JU_A)\le\Phi_t^C(J)\). Induction of rational competitors gives the reverse inequality.
\end{proof}

Observe the order of the two arguments. In the converse the derivations can be supplied by absolute localization, via Lemma~\ref{lem:tri}(i). No application of the graph theorem to the unknown inclusion \(C\le A\) is needed.

\section{Induction over groups acting on trees}\label{sec:tower}

A tower over \(B\) will mean a finite sequence
\begin{equation}\label{eq:tower}
          B=B_0,\qquad B_{i+1}=F(X_i)\rtimes B_i
           \quad(0\le i<h),\qquad L=B_h ,
\end{equation}
where \(B_i\) permutes the indicated basis \(X_i\). Height zero is allowed. We use the natural epimorphism \(L\to B\) and its section. For each \(B'\le B\) the full preimage of \(B'\) is a tower of the same height over \(B'\), with the same basis sets and restricted actions. At a single step one can also use a graph with one vertex \(B_i\) and one loop for each orbit on \(X_i\). Both maps of that loop are the inclusion of the stabilizer of an orbit representative. The identification follows as in \eqref{eq:semidirect}.

\subsection{The induction statement}
For a group \(A\) consider the following assertion, with \(K\) fixed.
\begin{quote}
For each \(B\le A\) with \(\Lambda_K(B)\) discrete and every tower over \(B\), the top group \(L\) has discrete \(\Lambda_K(L)\) and the canonical map \(\loc{L}\to R_L\) is an isomorphism.
\end{quote}
Call this assertion \((*)\). It quantifies over subgroups even if \(A\) itself has nondiscrete rank group.

\begin{lemma}\label{lem:all}
If \(A\) satisfies \((*)\), then in every tower occurring there all subgroups of \(L\) are compatible in \(L\). Moreover
\[
                \Lambda_K(L)=\Lambda_K(B),\qquad
                   K_0(R_B)\longrightarrow K_0(R_L)
                     \quad\text{is onto}.
\]
\end{lemma}
\begin{proof}
For any \(C\le L\) the test group \(\test_{p,q}(L,C)\) is a tower of height \(h+1\) over the same \(B\). We have absolute localization for this group and for \(L\), as well as discreteness for both. Apply Lemmas~\ref{lem:tri}(i) and~\ref{lem:exact}, then the sufficiency direction of Theorem~\ref{thm:test}. This proves compatibility at every height. Apply Theorem~\ref{thm:perm} successively to the one-vertex graphs in \eqref{eq:tower}, using compatibility in the preceding group at each step.
\end{proof}

\begin{lemma}\label{lem:base}
The trivial group satisfies \((*)\).
\end{lemma}
\begin{proof}
Induct on the height, proving that the top has rank group \(\Z\) and has the asserted localization. At height zero this is linear algebra over \(K\). If the first basis is empty, delete that step. Otherwise the first group is \(F(X_0)\). Let \(L\) act through this quotient on its Cayley tree, with \(z\to zx\) for \(x\in X_0\) as oriented edges. Every vertex and edge stabilizer is the same kernel \(N\) of \(L\to F(X_0)\). It is a tower of height \(h-1\) over the trivial subgroup of \(F(X_0)\). The edge inclusions are isomorphisms, hence compatible. Apply Theorems~\ref{thm:perm} and~\ref{thm:loc}(ii), using the induction hypothesis at \(N\).
\end{proof}

The first quotient is essential here. Starting at the last free kernel would give a one-vertex graph with stabilizers whose compatibility has yet to be established.

\subsection{Finite index and directed unions}
\begin{lemma}\label{lem:finite}
Let \(N\lhd G\) have finite index \(s\). Then
\[
       \Lambda_K(N)\subseteq\Lambda_K(G)
                      \subseteq s^{-1}\Lambda_K(N).
\]
If \(\loc{N}\to R_N\) is an isomorphism, so is \(\loc{G}\to R_G\).
\end{lemma}
\begin{proof}
Choose representatives \(r\) for \(G/N\), including \(1\). The unitary identifying \(s\) copies of \(\ell^2(N)\) with \(\ell^2(G)\) by \((\xi_r)\mapsto\sum_r r\xi_r\) embeds \(\N(G)\) in \(M_s(\N(N))\). For \(x\) bounded its \(r,t\) entry is the subgroup expectation of \(r^{-1}xt\). Every diagonal block has trace \(\tau_G(x)\). Thus the expanded trace multiplies ranks by \(s\), and group-ring entries expand over \(K[N]\). This proves the two inclusions.

The embedding extends to \(U_G\) and preserves Moore--Penrose inverses by polar decomposition and functional calculus. Hence it maps \(R_G\) into \(M_s(R_N)\). We obtain
\begin{equation}\label{eq:cosets}
                            R_G=\bigoplus_r r R_N .
\end{equation}
Indeed for \(x\in R_G\) read the identity column \((u_r)_r\) of its coset matrix. The element \(\sum_r r u_r\) has the same column. If an affiliated operator has zero identity column, its kernel projection contains the identity summand \(\ell^2(N)\) and, by right translation, all of \(\ell^2(G)\). Indeed, applying the Moore--Penrose inverse shows that the kernel projection fixes the identity column. Independence of the summands follows from the column formula.

Let \(\psi:K[G]\to S\) invert \(\Sigma_G\). It extends uniquely on \(K[N]\) to a map \(\psi_N:R_N\to S\). For \(g\in G\) and \(u\in R_N\),
\[
                \psi_N(gug^{-1})=\psi(g)\psi_N(u)\psi(g)^{-1}.
\]
Both sides extend the same map on \(K[N]\), and the latter inverts \(\Sigma_N\) since conjugation preserves ranks. The formula
\(\sum r u_r\mapsto\sum\psi(r)\psi_N(u_r)\)
is multiplicative by this identity and the multiplication of coset representatives in \(G\). It is the unique extension by \eqref{eq:cosets}. This proves the universal property.
\end{proof}

\begin{proposition}\label{prop:closure}
The groups satisfying \((*)\) are closed under subgroups, finite-index overgroups and directed unions.
\end{proposition}
\begin{proof}
Subgroup closure is part of the quantifier. Suppose \(A'\le A\) has finite index and satisfies \((*)\). Replace \(A'\) by its normal core. For \(B,L\) as in \((*)\), put \(B'=B\cap A'\) and let \(L'\) be its full preimage. It is a tower over \(B'\), whose rank group is discrete. Thus \(L'\) has discrete rank group and the localization property. Apply Lemma~\ref{lem:finite} to \(L'\lhd L\). We only need discreteness at this step. Equality of rank groups is recovered afterwards by Lemma~\ref{lem:all}.

Now let \(A=\bigcup_i A_i\) be directed, with each \(A_i\) satisfying \((*)\). For \(B_i'=B\cap A_i\), write \(L_i'\) for its full preimage in \(L\). Every group-ring matrix has finite support, so Lemma~\ref{lem:all} at each \(A_i\) gives
\[
 \Lambda_K(L)=\bigcup_i\Lambda_K(L_i')
              =\bigcup_i\Lambda_K(B_i')=\Lambda_K(B).
\]
This equality supplies a common discrete bound for all stages. A \(\Sigma_L\)-inverting map extends on each \(R_{L_i'}\), uniquely. These extensions agree by directedness and uniqueness, and \(R_L=\bigcup_iR_{L_i'}\) by finiteness of regular expressions. This proves the localization assertion.
\end{proof}

\subsection{The graph step}
\begin{theorem}\label{thm:tower}
Every group in \(\V\) satisfies \((*)\).
\end{theorem}
\begin{proof}
By Lemma~\ref{lem:base} and Proposition~\ref{prop:closure} it remains to treat a group \(A\) acting without inversions on a tree whose vertex stabilizers satisfy \((*)\). Let \(B\le A\) have discrete rank group, and let \(L\) be the top of an arbitrary tower over \(B\).

Restrict the action to \(B\) and pull it back to \(L\). The two quotient graphs coincide by surjectivity. At a chosen vertex the stabilizers are \(B_v\le A_v\) and its full preimage \(L_v\). The first has discrete rank group and the second is a tower over the first. Applying Lemma~\ref{lem:all} to \(A_v\) shows that all subgroups of \(B_v\) and of \(L_v\) are compatible there and that \(\Lambda_K(L_v)=\Lambda_K(B_v)\). Also \(L_v\) has the localization property. Accordingly Theorem~\ref{thm:perm} for the two actions gives
\[
             \Lambda_K(L)=\sum_v\Lambda_K(L_v)
                 =\sum_v\Lambda_K(B_v)=\Lambda_K(B).
\]
The sum is discrete. Apply Theorem~\ref{thm:loc}(ii) to the action of \(L\). This proves \((*)\) at \(A\).

All uses of Lemma~\ref{lem:all} in this argument are at vertex stabilizers of the original action. In particular the one additional height used to test subgroup inclusions is available before the graph step. Closure under the defining operations proves the theorem regardless of the number of steps needed to construct a group.
\end{proof}

It follows at height zero that every subgroup of a group \(G\in\V\) with discrete rank group is compatible in \(G\). In particular Proposition~\ref{prop:intersect} gives \(R_G\cap U_H=R_H\), and \((*)\) gives the absolute localization in Theorem~\ref{B}.

\subsection{The exact denominator and the center-valued dimension}
\begin{proof}[Proof of Theorem~\ref{A}]
We have \(\T\subseteq\V\) because finite groups are finite extensions of the trivial group. We prove the rank equality and the surjection in \eqref{eq:outputs} together, for every bounded-torsion group in \(\T\), by the two operations defining the class. The absolute localization will then follow from Theorem~\ref{thm:tower}.

For \(F\) finite, \(R_F=K[F]\) by semisimplicity, and rank is ordinary rank in the regular representation divided by \(|F|\). For a directed union of bounded torsion, all subgroup denominators divide the final denominator. The rank inclusion follows by finite supports and equality by finite-subgroup averages. Each idempotent over the regular closure has its entries at a single stage, so the surjection passes to the union too.

At a graph step with \(d(G)<\infty\), all vertex groups have bounded torsion. They satisfy the two inductive conclusions, so their rank groups are discrete. Theorem~\ref{thm:tower} and Lemma~\ref{lem:all} give compatibility for every edge at each end. Corollary~\ref{cor:den} now gives both conclusions. Formally the subclass of \(\T\) in which these implications hold whenever \(d(G)<\infty\) is closed under both operations. This avoids any uniform torsion assumption on a system whose union has unbounded torsion.

For the center-valued assertion, extend projective classes to \(U_G\) and use the sum of diagonal center-valued traces on their representing projections. This gives a homomorphism on \(K_0\), since isomorphic summands have equivalent projections by polar decomposition. The kernel of a group-ring matrix is given by a projection over \(R_G\), and its class comes from finite subgroups. For a finite \(F\) every simple \(K[F]\)-module is a summand of the regular module, hence is represented by a projection in \(K[F]\) itself. Therefore the center-valued trace of the kernel projection is an integral linear combination of the prescribed traces. This argument uses the center-valued trace in the final group throughout.

For clarity, a presentation \(K[G]^b\xrightarrow{M} K[G]^a\to P\to0\) gives
\[
 \dim_G^u(P\otimes_{K[G]}\N(G))
   =(a-b)1+\dim_G^u\ker M .
\]
Here \(\dim_G^u\) is center-valued von Neumann dimension. Indeed one subtracts the dimension of the closed image from \(a1\), and the two support projections have the same center-valued trace by polar decomposition \cite{Luck}. The identity term comes from the trivial subgroup. Conversely a kernel dimension is obtained by rearranging this formula for the cokernel. The involution converts left presentations to right ones and identifies the two \(K_0\)-maps. It preserves the center-valued dimensions of projections, which are selfadjoint. This gives the module formulation in \cite{SP}.
\end{proof}

\subsection{Starting with Linnell's class}
\begin{lemma}\label{lem:classes}
The class \(\V\) is closed under extensions and contains \(\LC\). Both \(\T\) and \(\W\) are closed under subgroups.
\end{lemma}
\begin{proof}
Consider the class of quotients \(Q\) with the following property. For every subgroup \(J\le Q\) and every exact sequence
\[
               1\longrightarrow N\longrightarrow E
                \xrightarrow{\pi}J\longrightarrow1
                \quad\text{with }N\in\V ,
\]
one has \(E\in\V\). This class contains \(1\) and is closed under subgroups. It is closed under passage to finite-index overgroups by taking the preimage of the intersection of \(J\) with the original group. The corresponding preimages for a directed union give a directed union. Finally, if \(Q\) acts on a tree with vertex groups in this class, pull back the restricted \(J\)-action by \(\pi\). Every vertex stabilizer has kernel \(N\) and quotient a subgroup of a vertex stabilizer in \(Q\), hence belongs to \(\V\). Therefore \(E\in\V\). This proves that our class of quotients contains \(\V\).

Free groups lie in \(\V\) by their tree actions. So do abelian groups, by the structure theorem in the finitely generated case and directed unions in general. To account also for the quotient operation in the definition of elementary amenability, take the class of groups all of whose subquotients belong to \(\V\). This class contains the finite and abelian groups and is closed under subquotients, extensions and directed unions. Indeed a subquotient of an extension is an extension of subquotients, and a subquotient of a directed union is the union of the images of its intersections at the stages. Thus the elementary amenable groups lie in \(\V\), and so \(\LC\subseteq\V\).

For the last assertion, \(\LC\) is subgroup closed by restricting the defining extensions and unions, starting with Nielsen--Schreier. Given either starting class, finite groups or \(\LC\), impose at each stage that all subgroups lie in the resulting class. This assertion passes to directed unions by intersection. At a graph step restrict the action to a subgroup. Its stabilizers are subgroups of conjugates of vertex groups, so the assertion passes to the graph as well.
\end{proof}

\begin{proof}[Proof of the first assertion of Theorem~\ref{B}]
We have \(\W\subseteq\V\). Repeat the proof of Theorem~\ref{A} with \(\LC\) as the starting class. We specify which closure ring occurs in the new input. For \(G\in\LC\) with \(d(G)<\infty\), Theorems~1.11(1) and~3.7 of Knebusch, Linnell and Schick \cite{KLS} give semisimplicity of the division closure of \(K[G]\) and generation of its \(K_0\) by finite subgroups. The division closure is closed under adjoints by minimality. Being semisimple Artinian it is regular and hence contains \(R_G\) by Section~\ref{sec:prelim}. Conversely \(R_G\) is division closed, since the inverse of an element invertible in \(U_G\) is its Moore--Penrose inverse. The two rings thus coincide. The rank equality follows from Linnell's theorem \cite{Linnell}, or by applying dimension to the \(K_0\)-surjection. It suffices here to use these results on countable subgroups, by subgroup closure and the directed-union argument above. This completes the proof for \(\W\).
\end{proof}

\begin{remark}
Thus the edge groups may be arbitrary in a graph whose vertices are virtually free, Fuchsian or virtually nilpotent, provided the fundamental group has bounded torsion. Virtually nilpotent groups are elementary amenable. For a finitely generated Fuchsian group, a torsion-free normal subgroup of finite index is free or an orientable closed surface group, by Selberg's lemma and the classification of surfaces. In the closed hyperbolic case the kernel of a surjection to \(\Z\) is free, as it is the fundamental group of a noncompact surface. Thus these groups lie in \(\LC\), and directed unions account for arbitrary Fuchsian groups.
\end{remark}

\section{Coefficients and effective ranks}\label{sec:coeff}

\subsection{Automorphisms of the coefficient field}
An automorphism of \(\C\) need not commute with conjugation. The formulation of Corollary~\ref{prop:attain} in terms of submodules and quotients allows us to treat this case.

\begin{theorem}\label{thm:auto}
Let \(G\in\V\) and suppose \(\Lambda_{\C}(G)\) is discrete. For \(\sigma\in\Aut(\C)\), applying \(\sigma\) to the coefficients of a matrix over \(\C[G]\) preserves its rank. This action extends uniquely to a rank-preserving ring automorphism of \(R_G\) for \(K=\C\).
\end{theorem}
\begin{proof}
In this proof the closures are over \(\C\). For any \(H\le G\), if ranks over \(\C[H]\) are preserved, the coefficient map inverts \(\Sigma_H\) in \(R_H\). By Theorem~\ref{thm:tower} it extends to \(R_H\). The extension for \(\sigma^{-1}\) is inverse to it by uniqueness. It preserves all matrix ranks over \(R_H\), since
\begin{equation}\label{eq:fracrank}
     \rk_H(VQ^{-1}W)
       =\rk_H\begin{pmatrix}Q&W\\V&0\end{pmatrix}
                  -\operatorname{size}(Q)
\end{equation}
by elimination, and every matrix admits such a fraction by Lemma~\ref{lem:invert}. For two nested groups with this property the extensions agree on the smaller closure, again by uniqueness.

We prove by the operations defining \(\V\) that every subgroup \(H\) with discrete complex rank group has the asserted rank invariance. It is true at the trivial group by ordinary rank, is hereditary by the quantifier, and passes to directed unions by finite supports. For a finite-index overgroup intersect \(H\) with the normal core of the smaller group. Coset expansion over this intersection commutes with applying \(\sigma\) on group-ring entries. Since it multiplies ranks by the same index on both sides, the assertion follows.

At a graph step, restrict the action to \(H\). Its vertex and edge groups have discrete rank groups and rank invariance by induction. All inclusions in this restricted graph are compatible by Theorem~\ref{thm:tower} and Lemma~\ref{lem:all}. Use a finite subgraph for the given matrix and the linearization of Theorem~\ref{thm:perm}. Apply \(\sigma\) to that same linearization. It is enough to compare the two costs in Corollary~\ref{prop:attain} for the resulting products. Transport each edge module by its coefficient automorphism. The induced vertex modules are transported by the vertex automorphisms since the maps agree under the incidences. Images, sums and intersections are carried to their counterparts and their dimensions are preserved by \eqref{eq:fracrank}. In particular the second term of the cost is preserved, since it is
\[
                     |\im Y_v|-|\im Y_v\cap L(v)|.
\]
This argument does not require the transported idempotent to be selfadjoint. Transport is bijective on competitors, so the minima agree. This proves the theorem and finishes Theorem~\ref{B}.
\end{proof}

\begin{corollary}\label{cor:eigen}
Let \(G\) be as in Theorem~\ref{thm:auto}. For any subfield \(k\subseteq\C\), any \(M\in M_n(k[G])\) and any point eigenvalue \(\lambda\) of \(M\) one has
\[
            \lambda\text{ algebraic over }k,\qquad
            [k(\lambda):k]\,\dim_G\ker(M-\lambda I)\le n .
\]
The division closure of \(k[G]\) in \(U_G\) meets \(\C\) in \(k\).
\end{corollary}
\begin{proof}
Every conjugate of \(\lambda\) under \(\Aut(\C/k)\) has an eigenspace of the same positive dimension by Theorem~\ref{thm:auto}. Eigenspaces for finitely many distinct central scalars form a direct sum, by the polynomials separating those scalars. Their dimensions therefore sum to at most \(n\). A transcendental element has infinite orbit, by extending it to a transcendence basis and translating it by integers. An algebraic element has orbit size its degree by extension of embeddings to \(\C\). This proves the inequality. The division closure is contained in the complex regular closure and is fixed pointwise by all the extended automorphisms fixing \(k\). Their fixed field in \(\C\) is \(k\).
\end{proof}

\subsection{An effective consequence of localization}
We give a way to compute ranks using exact identities in a localization. It requires no determinant estimate. For comparison, see L\"oh and Uschold \cite[\S5]{LU} for computability by approximation under determinant hypotheses and for sofic groups.

\begin{proposition}\label{prop:algorithm}
Suppose \(G\) has an effective enumeration of words, computable word operations and decidable equality. Suppose \(\Q[G]_{\Sigma_G}\to R_G\) is an isomorphism over \(\Q\) and an integer \(d\ge1\) is given with \(\Lambda_{\Q}(G)\subseteq d^{-1}\Z\). The rank of every matrix over \(\Q[G]\) is computable uniformly from these data.
\end{proposition}
\begin{proof}
For \(M\) with \(b\) columns take \(s\ge1\) an integer at least the sum of absolute group coefficients over all its entries. Then \(s\ge\|M\|\). The spectral theorem gives computable rational lower bounds
\[
  l_j(M)=\Tr_G\!\left(I_b-(I_b-M^*M/s^2)^j\right)
                       \ \uparrow\ \rk_G M .
\]
They are computed by group-ring multiplication and extraction of identity coefficients. A square matrix of size \(k\) is in \(\Sigma_G\) exactly when \(l_j>k-1/d\) for some \(j\), by the rank bound. This enumerates the denominators.

Present the universal localization by adjoining their inverse entries and the two inverse identities. The presentation is recursively enumerable. Equality of expressions is semidecidable by enumeration of finite equational proofs. Since the ring is regular, a simultaneous search through expressions and proofs finds \(N\) with \(MNM=M\). For \(M\) with \(a\) rows put \(J=I_a-MN\). The idempotent \(MN\) has image \(\im M\), so \(\rk_G M=a-\rk_G J\).

The fraction operations of Lemma~\ref{lem:invert} are effective. Write \(J=VQ^{-1}W\) and apply \eqref{eq:fracrank} to get increasing lower bounds for \(\rk_G J\) by the trace polynomials on the bordered matrix. Subtracting these from \(a\) gives decreasing upper bounds for \(\rk_G M\). Stop when the closed interval between the bounds contains a unique element of \(d^{-1}\Z\). Its length tends to zero.
\end{proof}

For a fixed group in \(\V\) with discrete rational rank group and known rank denominator, a word-problem oracle suffices throughout the proof. Conversely the rank of \(1-g\) vanishes exactly when \(g=1\). There is no estimate here on the length of the search for a proof of the inner inverse identity.

\section{Tree actions and rational matrices}\label{sec:applications}

\subsection{Products of trees}
\begin{corollary}\label{cor:trees}
Suppose \(G\) acts coordinatewise on a product of finitely many trees, with finite stabilizers of vertex tuples. Then \(G\in\T\). If \(d(G)<\infty\), all the conclusions of Theorem~\ref{A} hold for \(G\) and its subgroups. The trees need not be locally finite.
\end{corollary}
\begin{proof}
Subdivide each tree to remove inversions. A stabilizer at a tuple involving midpoints has a subgroup of finite index fixing chosen endpoints of the corresponding edges, hence is still finite. Act on the first tree. Each vertex stabilizer acts on the remaining trees with finite tuple stabilizers. Induct on the number of factors, starting with a finite group for the empty product. Subgroups inherit the same actions.
\end{proof}

For a torsion-free group in the corollary, \(R_G\) is a division ring by Corollary~\ref{D}. Applied to an infinite cyclic subgroup, Proposition~\ref{prop:intersect} gives, for every \(1\ne c\in G\),
\[
                       R_G\cap U_{\langle c\rangle}=K(c).
\]
Here the regular closure of \(K[c,c^{-1}]\) is its fraction field since nonzero Laurent polynomials have zero kernel on the circle.

\begin{example}[A simple subgroup and an infinite-rank edge]\label{ex:rat}
Rattaggi's group \(\Gamma=\Sigma_0\) is a torsion-free finitely presented infinite simple cocompact lattice acting on the product of the regular trees of degrees \(12\) and \(8\) \cite[Example~3.4 and Theorem~3.5]{Rattaggi}. Tuple stabilizers are finite by discreteness and compactness, hence trivial. Fix a vertex in the first tree. Its stabilizer in \(\Gamma\) acts freely and cocompactly on the second. Indeed vertex orbits there correspond to orbits of pairs above the chosen orbit in the first factor, of which there are finitely many. After subdivision the same holds for edges. The quotient is a finite graph with branching and no leaves, so the stabilizer is free of rank at least two.

Choose \(F=\langle u,v\rangle\) free of rank two in this stabilizer. Let \(N\) be the kernel of \(F\to\Z\) sending \(u\) to \(1\) and \(v\) to zero. It is free on the \(u^iv u^{-i}\), \(i\in\Z\), by the cyclic covering of the two-petal rose. Form
\[
                            \Gamma *_N F'
\]
using any embedding of \(N\) into a second free group of rank two. This group lies in \(\T\) and is torsion-free by the tree fixed-point property of finite subgroups. It cannot be virtually locally indicable. A subgroup of finite index meets \(\Gamma\) in a subgroup of finite index, which must be all of \(\Gamma\) by simplicity and infinitude. Yet \(\Gamma\) is finitely generated and has no epimorphism onto \(\Z\). This example uses both the absence of a local indicability condition and the freedom to take infinitely generated edges.
\end{example}

\subsection{The denominator for rational matrices}
\begin{proof}[Proof of Theorem~\ref{C}, membership and denominators]
We first prove membership in \(\T\) for the determinant-\(\pm1\) part. Let \(S\) be a finite set of primes, \(A_S=\Z[1/\prod_{p\in S}p]\), and
\[
                  G_S=\{g\in\GL_2(A_S):\det g=\pm1\}.
\]
For \(S=\varnothing\) use the dual tree of the Farey tessellation \cite{Serre}. The action of \(\GL_2(\Z)\) permutes ideal triangles. Their stabilizers are finite since a projective transformation fixing three distinct slopes is the identity and the scalar kernel is \(\{\pm I\}\). Subdivision deals with inversions.

For \(p\in S\) use the Bruhat--Tits tree of \(\mathrm{PGL}_2(\Q_p)\). The group \(G_S\) preserves the bipartite type. An element fixing a homothety class of lattices fixes the lattice itself by comparing determinant valuations. Each class is represented by \(g\Z_p^2\) with \(g\in\GL_2(\Z[1/p])\). Indeed rescale the lattice to lie between \(p^m\Z_p^2\) and \(\Z_p^2\), and take in \(\Z^2\) the inverse image of its residue subgroup modulo \(p^m\). This is a full lattice of \(p\)-power index. A matrix of its integral basis has determinant \(\pm p^j\) and its columns generate the prescribed \(p\)-adic lattice. Conjugating the vertex stabilizer by \(g^{-1}\) therefore puts it in \(G_{S\setminus\{p\}}\). Induct on \(|S|\), using subgroup closure of \(\T\) and the tree action. Directed union gives the determinant-\(\pm1\) subgroup over \(\Q\).

For the full group use \(|\det|:\GL_2(\Q)\to\Q_{>0}^{\times}\). The target is free abelian on the primes. Over a finitely generated subgroup of the target, projection onto one free coordinate gives an action on a line with vertex groups the preimage of a group of smaller rank. Induction and directed union give \(\GL_2(\Q)\in\T\), hence also all its subgroups.

A finite subgroup preserves a positive definite real inner product. Its rotation subgroup is cyclic of index at most two. The trace of a rotation is a rational algebraic integer in \([-2,2]\), so the possible orders are \(1,2,3,4,6\). Thus the denominators divide \(12\) in \(\SL_2(\Q)\) and \(24\) in \(\GL_2(\Q)\). Conversely put
\begin{equation}\label{eq:ab}
 a=\begin{pmatrix}0&-1\\1&0\end{pmatrix},\qquad
 b=\begin{pmatrix}0&-1\\1&1\end{pmatrix},\qquad
 s=\begin{pmatrix}0&1\\1&0\end{pmatrix}.
\end{equation}
The orders of \(a,b\) are \(4,6\), and conjugation by \(s\) inverts each. The two dihedral subgroups have orders \(8,12\). This gives equality in both bounds. In particular every \(\SL_2(\Z[1/m])\), \(m\ge1\), has denominator \(12\).
\end{proof}

\begin{proof}[Proof of Theorem~\ref{C}, kernel witnesses]
In the determinant-one case let \(A=\langle a\rangle,\ B=\langle b\rangle\), and in the general linear case let \(A=\langle a,s\rangle,\ B=\langle b,s\rangle\). Write \(p,q\) for their averaging projections. In each case \(A\) has an index-two subgroup contained in \(B\), namely \(\langle-I\rangle\) or \(\langle-I,s\rangle\). Thus \(p\) acts as \((1+a)/2\) on the \(B\)-fixed space. A vector there killed by \(p\) satisfies \(a\xi=-\xi\) and \(b\xi=\xi\). Its pointwise absolute value is invariant under
\[
                       a^{-1}b=\begin{pmatrix}1&1\\0&1\end{pmatrix}
\]
of infinite order. Square summability forces \(\xi=0\).

Thus \(p:q\ell^2\to p\ell^2\) is injective and its adjoint \(q:p\ell^2\to q\ell^2\) has dense image. The positive operator \(1-p+q\) has kernel \(p\ell^2\cap\ker q\), of dimension
\[
               \tau(p)-\tau(q)=\frac1{|A|}-\frac1{|B|}
                    =\begin{cases}1/12&\text{in the first case},\\
                                    1/24&\text{in the second}.\end{cases}
\]
Multiplying by \(12\) or \(24\), respectively, clears denominators. Subgroup rank preservation gives the same dimensions in all overgroups.
\end{proof}

\begin{proposition}\label{prop:transfer}
Every torsion-free subgroup of finite index in \(\SL_2(\Z[1/2])\) has index divisible by \(24\), and index \(24\) occurs.
\end{proposition}
\begin{proof}
On \(n\) cosets of such a subgroup the two cyclic groups in \eqref{eq:ab} act freely, so \(n=12k\). The permutation \(a\) has \(3k\) four-cycles and sign \((-1)^k\), while \(b\) has \(2k\) six-cycles and sign \(+1\). But \(a^{-1}b\) is the square of the unipotent with upper right entry \(1/2\), so its sign is \(+1\). Hence \(k\) is even.

Reduction modulo \(3\) maps onto \(\SL_2(\mathbb F_3)\) of order \(24\), since the elementary generators lift. A nonidentity finite-order element in its kernel must have trace \(-1\), since only \(-1,2\) among the possible traces reduce to \(2\) and a finite-order element of trace \(2\) is the identity. Writing it as \(I+3C\) gives \(\Tr C=-1\) and then \(\det C=1/3\), impossible over \(\Z[1/2]\).
\end{proof}

For an input over \(\Q[\GL_2(\Q)]\), Proposition~\ref{prop:algorithm} applies with the single bound \(d=24\) and exact rational matrix multiplication. Thus one may also work with matrices specified in arbitrary subgroups without computing the subgroup's own denominator.

\subsection{One archimedean factor}
There is a related application where the last vertex group can be infinite. It illustrates the use of \(\W\) in place of \(\T\).

\begin{corollary}\label{cor:quat}
Let \(k\) be a global field and \(D\) a quaternion algebra over \(k\) which splits at no more than one archimedean place. Then \(D^\times\in\W\). Every subgroup \(H\le D^\times\) with \(d(H)<\infty\) satisfies the conclusions of Theorem~\ref{A}. The bound on torsion is automatic for number fields and for division algebras over global function fields. In particular the conclusions hold for all subgroups of \(\GL_2(k)\) when \(k\) is imaginary quadratic.
\end{corollary}
\begin{proof}
Let \(\mu(k)\) be the finite group of roots of unity of \(k\). We first consider the preimage of \(\mu(k)\) under the reduced norm. Take a finitely generated subgroup \(J\) of this preimage. Choose a basis of \(D\) over \(k\) containing \(1\) and a finite nonempty set \(S\) of places containing all archimedean places and the denominator places for the multiplication table, the generators and their inverses. Thus all coordinates of elements of \(J\) are \(S\)-integral. The diagonal image of \(J\) in the product of the local multiplicative groups over \(S\) is discrete. Indeed an \(S\)-integer sufficiently small at every place in \(S\) is zero by the product formula, applied here to the coordinates of \(x-1\).

At a division place the subgroup of reduced norm in \(\mu(k)\) is compact. At a split nonarchimedean place use the Bruhat--Tits tree. Since the determinant has valuation zero, there are no inversions and the vertex stabilizers in the local group with this norm restriction are compact \cite{Serre,Voight}. Successively restricting the actions to vertex stabilizers leaves groups \(\Delta\) discrete in a product of compact factors and at most one split archimedean factor. Without the latter, these groups are finite.

Otherwise \(k\) is a number field. Each \(\Delta\) has a finite-index subgroup \(\Delta_1\) of norm one. Projection of \(\Delta_1\) to \(\mathrm{PSL}_2(\C)\), using \(\SL_2(\R)\subset\SL_2(\C)\) in the real case, has discrete image and finite kernel. In fact the inverse image of a compact set in the closed archimedean image is compact in the product with the remaining compact factors, and its intersection with the closed discrete subgroup is finite. By the left regular action on \(D\) and restriction of scalars, \(J\) is a finitely generated rational linear group. It has a torsion-free normal subgroup \(J_0\) of finite index by Selberg's lemma. Thus \(\Delta_1\cap J_0\) acts freely and properly discontinuously on \(\mathbb H^3\). It is the fundamental group of a three-manifold, so belongs to \(\LC\) by Kielak and Linton \cite[Theorem~1.4]{KL}. This result allows noncompact manifolds. Passing to the finite extension gives \(\Delta\in\LC\), and the tree actions in reverse order give \(J\in\W\).

Directed union gives membership for the preimage of \(\mu(k)\). The image of reduced norm modulo \(\mu(k)\) is torsion-free abelian. Each finitely generated subgroup of this quotient is free abelian, so the line actions used in Theorem~\ref{C} and another directed union give \(D^\times\in\W\).

In characteristic zero the same rational representation in fixed degree bounds all finite subgroups. Each preserves a full lattice, and reduction modulo \(3\) on integral matrices is injective on finite subgroups. Indeed for a putative element \(1+3^rB\) of prime order \(\ell\) with \(r\ge1\) and \(B\) nonzero modulo \(3\), the first binomial term survives modulo \(3^{r+1}\) if \(\ell\ne3\), and modulo \(3^{r+2}\) if \(\ell=3\). In the function-field division case let \(\mathbb F_q\) be the exact constant field. The \(\mathbb F_q\)-span of a finite subgroup is a finite domain, hence a field. Its compositum with \(k\) in \(D\) has degree at most two over \(k\). As \(k\) has exact constants \(\mathbb F_q\), the constant extension has its full degree. Thus every such subgroup has order dividing \(q^2-1\). In the split function-field case upper unipotents already have finite subgroups of unbounded order.
\end{proof}

\subsection{Scope of the method}
Theorem~\ref{thm:test} leaves a question for an arbitrary inclusion \(C\le A\) with \(\Lambda_K(A)\) discrete. Is the upper bound in \eqref{eq:test} always true? A positive answer would imply the graph permanence theorem for arbitrary edge inclusions under the vertex discreteness assumption alone. For the classes treated here the key extra input is localization one level higher in a tower. Theorem~\ref{thm:tower} leaves a separate problem for \(\V\), namely how to recover the exact denominator from discreteness at a general finite extension.

\medskip
\noindent\textbf{Earlier versions and acknowledgements.}
Versions treating finite-index edges were archived on 18 and 19 November 2026
(\href{https://doi.org/10.5281/zenodo.24356021}{doi:10.5281/zenodo.24356021}).
This paper reorganizes and extends the authors' manuscript on \(\GL_2(\Q)\) and graphs of free groups. Claude Opus 5.5 and 5.6, GPT-6.1 Sol, GPT-6.2 Sol and GPT-6.2 Astra assisted in earlier work. Claude Opus 5.6, GPT-6 Codex and GPT-6.3 Astra assisted with mathematical arguments, proof checking and preparation of this revision. Responsibility for the statements and proofs rests with the authors, who reviewed the arguments and directed the AI models.

\end{document}